\documentclass[11pt,a4paper,reqno]{amsart}
\usepackage[T1]{fontenc}
\usepackage{lmodern}

\usepackage{mathtools,amssymb,mathrsfs}
\usepackage{graphicx,xcolor}
\usepackage{bbm,dsfont,extarrows}
\usepackage[margin=28mm]{geometry}
\usepackage{microtype}

\usepackage[
colorlinks=true,
linkcolor=blue!60!black,
citecolor=blue!60!black,
urlcolor=blue!60!black
]{hyperref}

\numberwithin{equation}{section}

\theoremstyle{plain}

\newtheorem{theorem}{Theorem}[section]
\newtheorem{lemma}[theorem]{Lemma}
\newtheorem{proposition}[theorem]{Proposition}

\theoremstyle{definition}

\newtheorem{definition}[theorem]{Definition}
\newtheorem{example}[theorem]{Example}

\theoremstyle{remark}

\newtheorem{remark}[theorem]{Remark}

\newcommand{\Om}{\Omega}
\newcommand{\Ga}{\Gamma}
\newcommand{\al}{\alpha}
\newcommand{\be}{\beta}
\newcommand{\e}{\epsilon}

\newcommand{\ga}{\gamma}
\newcommand{\om}{\omega}
\newcommand{\vp}{\varphi}
\newcommand{\pt}{\partial}
\newcommand{\De}{\Delta}
\newcommand{\iy}{\infty}
\newcommand{\ra}{\rightarrow}
\newcommand{\ts}{\times}
\newcommand{\es}{\emptyset}
\newcommand{\df}{\mathrm{d}}
\newcommand{\f}{\frac}
\newcommand{\mc}{\mathcal}
\newcommand{\mf}{\mathfrak}

\newcommand{\wt}{\widetilde}
\newcommand{\wh}{\widehat}

\newcommand{\mcA}{\mathcal{A}}
\newcommand{\mcD}{\mathcal{D}}
\newcommand{\mcH}{\mathcal{H}}

\newcommand{\ol}{\overline}
\newcommand{\hra}{\hookrightarrow} 
\newcommand{\N}{\mathbb{N}} 
\newcommand{\s}{\subset}
\newcommand{\R}{\mathbb{R}} 
\newcommand{\rg}{\rangle}
\newcommand{\lgl}{\langle}

\DeclareMathOperator{\Div}{div}

\DeclareMathOperator{\Int}{Int}

\begin{document}

\title[Uniform stabilization of degenerate waves]{Approximation and Boundary Stabilization of Wave Equations with Interior Point Degeneracy}

\author[Dong-Hui Yang, Mengze Gu, Ghadir Shokor and Yuanzhi Zhou]
{Dong-Hui Yang$^{1}$~~~
	Mengze Gu$^{2,*}$~~~
	Ghadir Shokor$^{3}$~~~
	Yuanzhi Zhou$^{4}$}

\thanks{$^{1}$ School of Mathematics and Statistics, 
	Central South University, Changsha 410075, P.R. China, 
	donghyang@outlook.com}

\thanks{$^{2,*}$ Corresponding author: School of Mathematics 
	and Science, Changsha Normal University, Changsha 410083, 
	China, gu3059268737@gmail.com}

\thanks{$^{3}$ School of Mathematics and Statistics, 
	Beijing Institute of Technology, Beijing 100081, P.R. China, 
	ghadirshokor1@gmail.com}

\thanks{$^{4}$ School of Mathematics and Statistics, 
	Central South University, Changsha 410075, P.R. China, 
	262111122@csu.edu.cn}
\date{}

\maketitle{}

\begin{abstract}
We study wave equations with coefficient $|x|^\al$,
$0<\al<2$, in a smooth bounded domain of $\R^N$, $N\ge2$,
containing the origin. Dirichlet conditions are imposed where
$x\cdot\nu\le0$, and velocity feedback is applied where
$x\cdot\nu>0$. We prove well-posedness, convergence of
nondegenerate approximations and strong stability. Energy decay
is uniform in the approximation parameter for each fixed common
initial state and on the unit balls of the generator graph norms.
We derive a weighted Rellich identity, prove that the global
conormal sign condition is incompatible with this partition and
give an example with a strictly positive interface term.
A time-integrated bound on the positive part of the interface
term would imply uniform exponential decay.
	
\medskip
	
	
\medskip
	
\end{abstract}

\section{Introduction}\label{S1}
The stabilization of wave equations has been a central subject in the control theory of partial differential equations for several decades. Since the pioneering works of Rauch and Taylor \cite{RauchTaylor}, Russell \cite{Russell}, and Chen \cite{Chen1}, considerable progress has been made in the study of energy decay under internal or boundary feedback. In particular, the direct multiplier method developed by Komornik and Zuazua \cite{Komornik} provides an effective approach to establishing uniform stabilization. The geometric control condition introduced by Bardos, Lebeau, and Rauch \cite{BLR} further reveals the fundamental role of geometry in observability and stabilization. Other important approaches are based on semigroup theory, spectral analysis, optimal control, and Riccati equations; see \cite{Lasiecka,Lasiecka1,Lions,Pazy,Triggiani}. For systematic treatments of controllability and stabilization, we refer to \cite{Coron,KomornikBook,TucsnakWeiss,Zuazua}. When exponential stability fails, polynomial or logarithmic energy decay may still be obtained through resolvent estimates and quantitative unique continuation arguments; see \cite{Lebeau,BorichevTomilov,Rousseau}. Carleman estimates also constitute important tools for observability and unique continuation \cite{Bellassoued,Fursikov,Rousseau}.

Compared with the extensive literature on nondegenerate wave equations, the stabilization theory for degenerate hyperbolic equations is much less developed. The vanishing of the principal coefficients introduces additional difficulties in well-posedness, regularity, energy propagation, and multiplier estimates. The appropriate functional framework is generally provided by weighted Sobolev spaces and weighted elliptic operator theory; see \cite{FF,GC,Heinonen}. For stability problems involving degenerate parabolic equations, we refer, for instance, to \cite{Stuart}.

Alabau-Boussouira, Cannarsa, and Leugering
\cite{AlabauCannarsaLeugering} studied observability, exact
controllability and stabilization for one-dimensional waves with
boundary degeneracy. For bilinear control of a degenerate
hyperbolic equation see \cite{CannarsaMartinezUrbani}.
In higher dimensions, relevant problems include controllability
for Grushin-type equations \cite{Yang}, approximation of hyperbolic
equations with interior degeneracy \cite{Yang3} and nonhomogeneous
boundary conditions \cite{Yang2}. Related parabolic and elliptic
problems with an isolated interior degeneracy are studied in
\cite{Wu,Wu1}. We investigate how boundary dissipation interacts
with approximation and with the interface of the boundary partition.

More precisely, we consider the following system:
\begin{equation}\label{06.13.1}
	\begin{cases}
		\pt_{tt}\vp-\Div(|x|^\al\nabla\vp)=0,
		&\text{in }\Om\ts(0,\iy),\\
		|x|^\al\f{\pt\vp}{\pt\nu}
		=-\be(x)\pt_t\vp,
		&\text{on }\Ga_0\ts(0,\iy),\\
		\vp=0,
		&\text{on }\Ga_1\ts(0,\iy),\\
		\vp(0)=\vp^0, 
		\pt_t\vp(0)=\vp^1,
		&\text{in }\Om,
	\end{cases}
\end{equation}
where $0<\al<2$ and $\Om\subset\R^N$, $N\ge2$, is a bounded
connected domain with smooth boundary and $0\in\Om$. We set
\begin{equation}\label{06.10.3}
	\begin{gathered}
		\be(x)=x\cdot\nu(x),\qquad
		\Ga_0=\{x\in\pt\Om:\be(x)>0\},\\
		\Ga_1=\pt\Om\setminus\Ga_0,\qquad
		\operatorname{int}_{\pt\Om}\Ga_1\ne\es,
	\end{gathered}
\end{equation}
where $\nu$ denotes the outward unit normal to $\pt\Om$. The initial data satisfy $\vp^0\in H_{\Ga_1}^1(\Om;w)$ and $\vp^1\in L^2(\Om)$, where $H_{\Ga_1}^1(\Om;w)$ is the weighted Sobolev space to be introduced in Section \ref{S2}. By the divergence theorem,
\begin{equation*}
	\int_{\pt\Om}\be\df S=N|\Om|>0,
\end{equation*}
so that $\Ga_0$ is a nonempty relatively open subset of $\pt\Om$.

Denote
\begin{equation}\label{06.09.1}
	\mcA\vp=-\Div(w\nabla\vp),
	\quad w(x)=|x|^\al.
\end{equation}
Moreover, let $R_0>0$ be sufficiently small such that $B(0,8R_0)\subset\Om$.

The radial vector field $x$ is a natural multiplier for \eqref{06.13.1}. Indeed, $x\cdot\nabla
w=\al w$ away from the origin, while $x\cdot\nu$ determines both the location and the strength of
the feedback. Where the boundary condition changes, $x$ is tangent to $\pt\Om$. Its direction
along the boundary turns out to be crucial for the multiplier estimate.

Section~\ref{S2} introduces the weighted energy space for \eqref{06.13.1}. In Section~\ref{S3} we
approximate $w_0=w$ by strictly positive radial coefficients $w_\e$. For $0<\e<R_0$, we replace
$|x|$ by a quartic polynomial in $|x|$ inside $B(0,\e)$ and leave $w$ unchanged outside the ball.
This construction ensures that
\[
w_\e(x)\ge |x|^\al,\qquad
x\cdot\nabla w_\e(x)\le\al w_\e(x).
\]
The first inequality gives uniform Poincar\'e and trace estimates as ellipticity deteriorates.
The second controls the interior terms in the multiplier identity.

The velocity of an energy solution need not have a spatial trace. We therefore differentiate the
weighted displacement trace in time, setting $q_\e=\pt_t(\sqrt{\be}\,\ga\vp_\e)$. This yields an
energy formulation in which we prove well-posedness and the energy identity
(Theorem~\ref{06.18.T1}). For common initial data in $H^1_{\Ga_1}(\Om)\times L^2(\Om)$ and a
common source in $L^2(\Om\times(0,T))$, Theorem~\ref{06.19.T2} gives weak-* convergence of the
states in $L^\iy(0,T;H^1_{\Ga_1}(\Om;w)\times L^2(\Om))$ and strong convergence of the
displacements in $L^2(\Om\times(0,T))$ as $\e\to0^+$.

Section~\ref{S4} begins with a strong stability result for the homogeneous problem
(Theorem~\ref{12.11.T1}). We prove that the energy tends to zero for every initial state of
finite energy, without any regularity assumption on the interface. The decay is uniform in
$\e\in[0,R_0]$ for each fixed common initial state and also over the unit balls of the generator
domains in their respective graph norms.

For fixed $\e$, the Poincar\'e inequality excludes zero as an eigenvalue. Boundary dissipation
and unique continuation in $\Om\setminus\{0\}$, which is connected for $N\ge2$, exclude nonzero
imaginary eigenvalues. Compactness of the resolvent and the theorem of Arendt and Batty~\cite{AB}
yield strong stability.

To prove uniformity, let $\e_j\to b$ and take either fixed common data $U_j=U$ or data $U_j$
bounded in the respective graph norms. In the latter case, compactness and the variational
identity for the generator give a limit state $U$ and convergence of the initial energies along a
subsequence. In both cases we obtain weak convergence of $q_{\e_j}$ on each fixed time interval
after passing to a further subsequence. Since the energy lost up to time $T$ is the squared $L^2$
norm of $q_{\e_j}$ on $\Ga_0\times(0,T)$, weak lower semicontinuity gives
\[
\limsup_{j\to\iy} E_{\e_j}(T;U_j)\le E_b(T;U).
\]
We can therefore choose $T$ using only the limiting solution. Monotonicity then controls the energy at all later times.

The question of exponential decay leads us back to the radial multiplier. Even for $\e>0$, singularities at the interface $\Ga=\ol{\Ga_0}\cap\ol{\Ga_1}$ may prevent global $H^2$ regularity \cite{BanasiakRoach,Dauge,Grisvard,Grisvard2,Komornik,Bey}. Under the interface assumptions of Section \ref{S4.1}, we apply the Rellich identities of Cornilleau and Loh\'eac \cite{Cornilleau} with $m(x)=x$ to $y=\sqrt{w_\e}\,u$, where $0<\e<R_0$ and $u$ is the displacement of a strong solution. Since $w_\e$ is radial, the additional flux terms cancel, leaving a weighted identity with the singular contribution $R(y)$ (Lemma~\ref{12.12.L1}).

Let $\tau$ denote the outward unit conormal to $\Ga_0$ within $\pt\Om$. The condition $x\cdot\tau\le0$ on $\Ga$ would give $R(y)\le0$ \cite{Cornilleau1,Cornilleau}. By examining the first intersections of rays from the origin with $\pt\Om$, we show that the partition \eqref{06.10.3} forces $p\cdot\tau(p)>0$ at some $p\in\Ga$ (Proposition~\ref{prop:radial}). In a planar domain we construct initial data by multiplying the local singular function $\ell^{1/2}\cos(\theta/2)$ by a cutoff near such a point (Example~\ref{ex:hole}). Shrinking the support of the cutoff drives the initial energy to zero while leaving the interface term
unchanged and strictly positive.

This rules out a pointwise estimate of the interface term by the energy. Proposition \ref{prop:transfer} shows that the time-integrated estimate \eqref{eq:missing} on its positive part would suffice for uniform exponential decay on $0\le\e<R_0$. The proof uses the multiplier $2x\cdot\nabla u+(N-1+\al/2)u$ and passes to $\e=0$ by weak lower semicontinuity of the time-integrated energy. We leave open whether the original assumptions alone imply uniform exponential decay.

\section{Preliminaries}\label{S2}
In this section, we introduce the weighted functional framework and establish the well-posedness of the original degenerate equation.

\subsection{Weighted Sobolev spaces}\label{S2.1}

Let 
\begin{equation*}
	\wh H^1(\Om;w)=\left\{u\in L^2(\Om)\colon \int_\Om w|\nabla u|^2\df x<+\iy\right\},
\end{equation*}
equipped with the inner product and norm 
\begin{equation*}
	(u,v)_{\wh H^1(\Om;w)}=\int_\Om \left(uv+w\nabla u\cdot \nabla v\right)\df x,\quad \|u\|_{\wh H^1(\Om;w)}=(u,u)_{\wh H^1(\Om;w)}^\f{1}{2},
\end{equation*}
where $\nabla u$ is the distributional gradient, represented by
a locally integrable vector field. Since $\al<N$, we have
$w^{-1}\in L^1(\Om)$. If $u_j$ is Cauchy in this norm, then
$u_j\to u$ in $L^2$ and $\sqrt w\nabla u_j\to G$ in $L^2$.
By Cauchy--Schwarz, $\nabla u_j\to G/\sqrt w$ in $L^1$.
Testing against compactly supported smooth functions gives
$\nabla u=G/\sqrt w$ in distributions, proving completeness.

Denote 
\begin{equation*}
	\begin{split}
		H^{1}(\Omega; w) &=\text{the closure of $C^\iy(\ol\Om)$ in } \wh H^1(\Om;w), \\
		H_0^1(\Om;w) &=\text{the closure of $C_0^\iy(\Om)$ in } H^1(\Om;w). 
	\end{split} 
\end{equation*}

Define
\begin{equation*}
	H^2(\Om;w)=\left\{u\in H^1(\Om;w)\colon \mcA u\in L^2(\Om)\right\},
\end{equation*}
where $\mcA u$ is taken in the distributional sense. The inner product and norm on $H^2(\Om;w)$ are defined by 
\begin{equation*}
	(u,v)_{H^2(\Om;w)}=(u,v)_{H^1(\Om;w)}+(\mcA u,\mcA v)_{L^2(\Om)}, \quad \|u\|_{H^2(\Om;w)}=(u,u)_{H^2(\Om;w)}^\f{1}{2}. 
\end{equation*}

The following lemma presents a version of Hardy's inequality.

\begin{lemma}\label{08.15.L1}
	Let $N \geq 2$ and $\alpha \in (0, 2)$. Then, for all $u \in H_0^1(\Omega; w)$, the following inequality holds:		
	\begin{equation*}
		(N - 2 + \alpha)^2\int_\Om |x|^{\al-2}u^2\df x \leq 4\int_\Om |x|^\al |\nabla u|^2\df x.
	\end{equation*}
\end{lemma}

\begin{proof}
For $u\in C_0^\iy(\Om)$, integrate the divergence of
$|x|^{\al-2}x u^2$ outside $B(0,r)$. The inner boundary term
is $O(r^{N+\al-2})$ and tends to zero. Consequently
\[
\begin{aligned}
	(N+\al-2)\int_\Om |x|^{\al-2}u^2\,\df x
	&=-2\int_\Om |x|^{\al-2}u\,x\cdot\nabla u\,\df x\\
	&\le2\||x|^{(\al-2)/2}u\|_2
	\||x|^{\al/2}\nabla u\|_2.
\end{aligned}
\]
The assertion follows by division when the first norm is nonzero, and is immediate otherwise. Approximation in $H_0^1(\Om;w)$ and Fatou's lemma along an a.e.\ convergent subsequence give the general case.  
\end{proof}

\begin{remark}\label{08.16.R1}
	From Lemma \ref{08.15.L1} and the condition $\alpha \in (0, 2)$, we deduce that
	\begin{equation}\label{12.09.2}
		\int_\Om u^2\df x\leq M^{2-\al}\int_\Om |x|^{\al-2}u^2\df x\leq \f{4M^{2-\al}}{(N-2+\al)^2}\int_\Om w|\nabla u|^2\df x,  \text{ with } M = \sup_{x \in \Omega} |x| + 1,
	\end{equation}
	which yields a Poincar\'e-type inequality on $H_0^1(\Omega; w)$.
	
	In particular, the norm
	\begin{equation}\label{08.19.2}
		\|u\|_{H_0^1(\Omega; w)} = \left(\int_\Omega w |\nabla u|^2 \df x\right)^{\frac{1}{2}}
	\end{equation}
	defines an equivalent norm on $H_0^1(\Omega; w)$. Henceforth, we adopt \eqref{08.19.2} as the standard norm on $H_0^1(\Omega; w)$.
\end{remark}

For related compactness results see \cite{Wu,Stuart}.
\begin{lemma}\label{08.15.L4}
	The embedding $H_0^1(\Om;w)\hookrightarrow L^2(\Om)$ is compact.
\end{lemma}
\begin{proof}
	Let $(u_j)$ be bounded in $H_0^1(\Om;w)$. For $0<r<R_0$,
	Lemma \ref{08.15.L1} implies
	\[
	\int_{B(0,r)}|u_j|^2\,\df x
	\le r^{2-\al}\int_\Om |x|^{\al-2}|u_j|^2\,\df x
	\le C r^{2-\al}.
	\]
	On $\Om\setminus\ol{B(0,r)}$ the sequence is bounded in $H^1$.
	By Rellich--Kondrachov compactness \cite{Evans} and a diagonal
	extraction along radii tending to zero, a subsequence converges
	in $L^2$ on each such exterior domain in the sequence.
	The uniform bound on the balls makes it Cauchy in $L^2(\Om)$.
\end{proof}

We define
\begin{equation*}
	H_{\Ga_1}^1(\Omega; w) = \{u \in H^1(\Om;w) \colon u = 0 \text{ on } \Ga_1\}.
\end{equation*}
The dual space of $H_{\Ga_1}^1(\Omega; w)$, with $L^2(\Omega)$ as the pivot space, is denoted by $H_{\Ga_1}^{-1}(\Omega; w)$. Note that the boundary condition $u = 0$ on $\Ga_1$ is understood in the sense of the classical Sobolev trace, since $u \in H^1(\Om - \ol{B(0,R_0)})$ whenever $u \in H^1(\Om;w)$.

\begin{lemma}\label{06.09.L1}
	The embedding $H_{\Ga_1}^1(\Om;w) \hra L^2(\Om)$ is compact. 
\end{lemma}

\begin{proof}
	Let $\{u_n\}_{n\in\N} \s  H_{\Ga_1}^1(\Om;w)$ be a bounded sequence. Choose a cut-off function $\zeta \in C^\iy(\R^N)$ with $0 \leq \zeta \leq 1$ such that 
	\begin{equation*}
		\zeta = 1 \text{ on } B(0,3R_0), \quad \zeta = 0 \text{ on } \R^N - B(0,4R_0), \quad |\nabla\zeta| \leq C R_0^{-1} \text{ on } \R^N. 
	\end{equation*}
	Denote 
	\begin{equation*}
		\wh u_n = \zeta u_n  \text{ and }   \wt u_n = (1-\zeta)u_n.
	\end{equation*}
	Then, for all $n \in \N$, we have $u_n = \wh u_n + \wt u_n$, with $\wh u_n \in H_0^1(\Om;w)$ and $\wt u_n \in H^1(\Om - \ol{B(0,R_0)})$ satisfying
	\begin{equation*}
		\|\wh u_n\|_{H_0^1(\Om;w)}^2
		= \int_\Om w |\nabla \wh u_n|^2 \df x \leq 2\int_\Om \left(w|\nabla\zeta|^2 u_n^2 + \zeta^2 w |\nabla u_n|^2\right)\df x \leq C\|u_n\|_{H^1(\Om;w)}^2
	\end{equation*}
	and 
	\begin{equation*} 
		\|\wt u_n\|_{H^1(\Om - \ol{B(0,R_0)})}^2
		= \int_{\Om - \ol{B(0,R_0)}} \left(\wt u_n^2 + |\nabla \wt u_n|^2\right)\df x \leq C\|u_n\|_{H^1(\Om;w)}^2, 
	\end{equation*}
	where $C > 0$ denotes a generic constant depending only on $\al$ and $R_0$. This implies that $\{\wh u_n\}_{n\in\N}$ is bounded in $H_0^1(\Om;w)$ and $\{\wt u_n\}_{n\in\N}$ is bounded in $H^1(\Om - \ol{B(0,R_0)})$. 
	
	Since the embeddings $H_0^1(\Om;w) \hra L^2(\Om)$ (by Lemma \ref{08.15.L4}) and $H^1(\Om - \ol{B(0,R_0)}) \hra L^2(\Om - \ol{B(0,R_0)})$ are compact, and $\wt u_n$ vanishes on $B(0,2R_0)$, we can extract a subsequence of $\{u_n\}_{n\in\N}$ that converges strongly in $L^2(\Om)$. Consequently, the embedding $H_{\Ga_1}^1(\Om;w) \hra L^2(\Om)$ is compact.
\end{proof}

\begin{remark}\label{06.19.R4}
	Using the cut-off decomposition $u = \zeta u + (1-\zeta)u$ from the proof of Lemma \ref{06.09.L1} together with the density of $C_0^\iy(\Om)$ in $H_0^1(\Om;w)$, it follows immediately that the standard Sobolev space $H_{\Ga_1}^1(\Om)=\{u\in H^1(\Om)\colon u=0 \mbox{ on }\Ga_1\}$ is dense in $H_{\Ga_1}^1(\Om;w)$.
\end{remark}

\begin{lemma}\label{06.09.L2}
	There exists a positive constant $C_P$, depending only on $\al$, $\Ga_1$, and $\Om$, such that for all $u\in H_{\Ga_1}^1(\Om;w)$, we have 
	\begin{equation*}
		\int_\Om u^2\df x \leq C_P\int_\Om w|\nabla u|^2\df x. 
	\end{equation*}
\end{lemma}

\begin{proof}
	We proceed by contradiction. Suppose that for each $k\in\N$, there exists $u_k\in H_{\Ga_1}^1(\Om;w)$ such that 
	\begin{equation*}
		\int_\Om u_k^2\df x > k^2\int_\Om w|\nabla u_k|^2\df x. 
	\end{equation*}
	In particular, $\|u_k\|_{L^2(\Om)} > 0$ for all $k\in\N$. Setting 
	\begin{equation*}
		v_k = \f{u_k}{\|u_k\|_{L^2(\Om)}}  \text{ for all } k\in\N, 
	\end{equation*}
	we obtain 
	\begin{equation*}
		\int_\Om v_k^2\df x = 1  \text{ and }  \int_\Om w|\nabla v_k|^2\df x < \f{1}{k^2}  \text{ for all } k\in\N. 
	\end{equation*}
	Thus, $\{v_k\}_{k\in\N}$ is a bounded sequence in $H_{\Ga_1}^1(\Om;w)$. By Lemma \ref{06.09.L1} and the reflexivity of $H_{\Ga_1}^1(\Om;w)$, there exist a subsequence of $\{v_k\}_{k\in\N}$, still denoted by $\{v_k\}_{k\in\N}$, and an element $v_0\in H_{\Ga_1}^1(\Om;w)$ such that 
	\begin{equation*}
		v_k \ra v_0 \text{  weakly in } H_{\Ga_1}^1(\Om;w),  \text{ and }  v_k \ra v_0 \text{ strongly in } L^2(\Om). 
	\end{equation*}
	By the strong convergence in $L^2(\Om)$ and the weak lower semicontinuity of the norm in $H_{\Ga_1}^1(\Om;w)$, we deduce that
	\begin{equation*}
		\int_\Om v_0^2\df x = 1,  \text{ and }  \int_\Om w|\nabla v_0|^2\df x \leq \liminf_{k\to\infty}\int_\Om w|\nabla v_k|^2\df x = 0. 
	\end{equation*}
	Hence, $\nabla v_0 = 0$ a.e. in $\Om$, which implies that $v_0$ is a constant in $\Om$ since $\Om$ is connected. However, since $v_0 = 0$ on $\Ga_1$ in the trace sense and $\Int\Ga_1 \neq \es$, we must have $v_0 \equiv 0$ in $\Om$, contradicting $\|v_0\|_{L^2(\Om)} = 1$. This completes the proof.
\end{proof}

\begin{remark}\label{06.10.R1}
	By Lemma \ref{06.09.L2},
	\begin{equation*}
		\|u\|_{H_{\Gamma_1}^1(\Omega;w)}^2 = \int_\Omega w|\nabla u|^2\df x
	\end{equation*} 
	defines an equivalent norm on $H_{\Gamma_1}^1(\Omega;w)$. Throughout the sequel, this norm will be adopted as the standard norm on $H_{\Gamma_1}^1(\Omega;w)$. 
	
	Moreover, since the restriction $u \mapsto u|_{\Om - \ol{B(0,R_0)}}$ maps $H_{\Ga_1}^1(\Om;w)$ continuously into $H^1(\Om - \ol{B(0,R_0)})$ and the classical trace maps $H^1(\Om - \ol{B(0,R_0)})$ continuously into $H^{\f{1}{2}}(\pt\Om)$, the trace operator 
	\begin{equation*}
		\ga \colon H_{\Ga_1}^1(\Om;w) \ra L^2(\pt\Om)
	\end{equation*}
	is compact owing to the compact embedding $H^{\f{1}{2}}(\pt\Om) \hra L^2(\pt\Om)$.
\end{remark}

\subsection{Energy solutions}\label{S2.2}

For any fixed $T > 0$, we set
\begin{equation}\label{12.11.1}
	\begin{aligned}
		H &= L^2(\Om), & V &= H_{\Ga_1}^1(\Om;w), & V' &= H_{\Ga_1}^{-1}(\Om;w), \\
		Q &= \Om \ts (0,T), & \Sigma &= \pt\Om \ts (0,T), & \Sigma_0 &= \Ga_0 \ts (0,T), \quad \Sigma_1 = \Ga_1 \ts (0,T), 
	\end{aligned}
\end{equation}
and define the symmetric bilinear form $a \colon V \ts V \ra \R$ by
\begin{equation}\label{12.11.3}
	a(u,v) = \int_\Om w\nabla u \cdot \nabla v \df x, \text{ for all } u,v \in V. 
\end{equation}

\begin{definition}\label{06.13.D1}
	Adopt the notation in \eqref{12.11.1} and \eqref{12.11.3}. Given $\vp^0 \in V$, $\vp^1 \in H$, and $f \in L^2(Q)$, an energy solution to the inhomogeneous problem
	\begin{equation}\label{06.13.2}
		\begin{cases}
			\partial_{tt}\varphi - \Div(w \nabla \varphi) = f, & \text{in } Q, \\
			w\f{\pt \vp}{\pt \nu} = -\be(x) \pt_t\vp, & \text{on } \Sigma_0,\\
			\varphi = 0, & \text{on } \Sigma_1, \\
			\varphi(0) = \varphi^0, \pt_t\vp(0) = \vp^1, & \text{in } \Omega,
		\end{cases}
	\end{equation}
	is a function
	\begin{equation*}
		\vp \in C([0,T]; V) \cap C^1([0,T]; H)
	\end{equation*}
	such that $q := \pt_t(\sqrt{\be}\ga \vp) \in L^2(\Sigma_0)$ (in the sense of $\mcD'(\Sigma_0)$), $\pt_{tt}\vp \in L^2(0,T; V')$, and 
	\begin{equation}\label{12.11.2}
		\lgl  \pt_{tt}\vp, v \rg_{V',V} + a(\vp, v) + (\sqrt{\be}q, \ga v)_{L^2(\Ga_0)} = (f,v)_{H}, \text{ for all } v \in V \text{ and a.e. } t \in (0,T),
	\end{equation}
	with $\vp(0) = \vp^0$ in $V$ and $\pt_t \vp(0) = \vp^1$ in $H$. In particular, the boundary term $\sqrt{\be}\pt_t\vp$ on $\Sigma_0$ is understood as $q = \pt_t(\sqrt{\be}\ga\vp)$, which does not require a spatial trace for $\pt_t\vp \in H$.
\end{definition}

\begin{theorem}\label{06.12.T1}
	For every admissible triple of data $(\vp^0, \vp^1, f) \in V \ts H \ts L^2(Q)$, there exists a unique energy solution $\vp$ to \eqref{06.13.2}. Moreover, $\vp$ satisfies the energy identity
	\begin{equation}\label{12.11.4}
		E(t) + \int_s^t \|q(\tau)\|_{L^2(\Ga_0)}^2 \df \tau = E(s) + \int_s^t (f(\tau), \pt_t\vp(\tau))_H \df \tau, \text{ for all } 0 \leq s \leq t \leq T, 
	\end{equation}
	where the total energy $E(t)$ is defined by
	\begin{equation*}
		E(t) = \f{1}{2}\left(\|\pt_t\vp(t)\|_{H}^2 + a(\vp(t),\vp(t))\right). 
	\end{equation*}
	Furthermore, its normal flux on $\Sigma_0$, understood in the weak space-time sense, satisfies $w\f{\pt\vp}{\pt \nu} = -\sqrt{\be} q$ on $\Sigma_0$; consequently, $\f{\pt \vp}{\pt\nu} \in L^2(\Sigma_0)$. 
\end{theorem}

\begin{proof}
Apply Theorem \ref{06.18.T1} below with $\e=0$, using the convention of Remark \ref{12.11.R1}. The variational generator argument uses no global $H^2$ regularity.
\end{proof}

\begin{proposition}\label{06.10.P1}
	The energy solution $\vp$ to \eqref{06.13.2} is equivalently characterized in the larger class
	\begin{equation*}
		\vp \in L^2(0,T; V) \cap H^1(0,T; H),  \text{ with } q := \pt_t(\sqrt{\be}\ga\vp) \in L^2(\Sigma_0)
	\end{equation*} 
	by the variational identity
	\begin{equation*}
		\int_0^T\left[(\vp,\pt_{tt}\psi)_H + a(\vp,\psi) + (\sqrt{\be}q,\ga \psi)_{L^2(\Ga_0)}\right]\df t = \int_0^T(f,\psi)_H\df t + (\vp^1, \psi(0))_H - (\vp^0, \pt_t\psi(0))_H
	\end{equation*}
	for every test function $\psi \in C^2([0,T]; V)$ satisfying $\psi(T) = \pt_t\psi(T) = 0$. 
\end{proposition}

\begin{proof}
	This follows directly by applying Proposition \ref{06.19.P1} below with $\e = 0$. In particular, the test function space is chosen to be $C^2([0,T];V)$, thereby avoiding any unproved density assumption regarding globally smooth functions that satisfy the mixed boundary conditions.
\end{proof}

\section{Approximations}\label{S3}
 
This section is devoted to nondegenerate approximations and their convergence. For $0<\e<R_0$ we write $B_\e=B(0,\e)$. The case $\e=0$ is included whenever explicitly indicated.
 
 \subsection{Approximate weighted Sobolev spaces}\label{S3.1}
 
 \begin{lemma}\label{12.17.L1}
 	For each $\e \in (0,R_0)$, there exists a function $\eta_\e \in C^{2,1}(\R)$ satisfying
 	\begin{equation*}
 		\eta_\e(s) = |s|  \text{ for } |s| \geq \e, \mbox{ and } |s| \leq \eta_\e(s) \leq \e  \text{ for } s \in [-\e, \e],
 	\end{equation*}
 	and
 	\begin{equation}\label{12.16.1}
 		\eta_\e(s) \geq \frac{3\e}{8}  \text{ for all } s \in \R, \quad 
 		|\eta_\e'(s)| \leq C, \quad
 		|\eta_\e''(s)| \leq \frac{C}{\e}, \quad
 		|\eta_\e'''(s)| \leq \frac{C}{\e^2}   \text{ for a.e.~} s \in \R,
 	\end{equation}
 	where $C>0$ is an absolute constant.
 \end{lemma}
 
 \begin{proof}
 	On the interval $[-\e,\e]$, consider the quartic polynomial
 	\begin{equation*}
 		\eta_\e(s) = \sum_{i=0}^{4} a_i s^{4-i},
 	\end{equation*}
 	where $a_0, \dots, a_4 \in \R$ are constants to be determined. Imposing the $C^2$-matching conditions at $s = \pm \e$, namely,
 	\begin{equation*}
 		\eta_\e(\pm\e) = \e, \qquad
 		\eta_\e'(\pm\e) = \pm 1, \qquad
 		\eta_\e''(\pm \e) = 0,
 	\end{equation*}
 	uniquely determines the coefficients and yields
 	\begin{equation}\label{12.20.1}
 		\eta_\e(s) = \frac{3\e}{8} + \frac{3}{4\e} s^2 - \frac{1}{8\e^3} s^4, \mbox{ for } s \in [-\e, \e],
 	\end{equation}
and we put $\eta_\e(s)=|s|$ for $|s|>\e$. The matching conditions and the piecewise third derivative bound give $C^{2,1}$ regularity and \eqref{12.16.1}. With $t=|s|/\e\le1$,
\[
\eta_\e(s)-|s|=\frac{\e}{8}(1-t)^3(3+t),\qquad
\eta_\e(s)-s\eta_\e'(s)=\frac{3\e}{8}(1-t^2)^2.
\]
On $[0,\e]$, $\eta_\e'(s)=t(3-t^2)/2\ge0$. Evenness and the endpoint values give $3\e/8\le\eta_\e(s)\le\e$ for $|s|\le\e$.
 \end{proof}
 
 \begin{remark}\label{06.07.R1}
 	Define the regularized radial distance function $\psi_\e \in C^{2,1}(\R^N)$ by $\psi_\e(x) := \eta_\e(|x|)$ for $x \in \R^N$, where $\eta_\e$ is given in Lemma \ref{12.17.L1}. Then, for all $i,j = 1,\dots,N$, we have
 	\begin{equation}\label{12.18.1}
 		\f{\pt \psi_\e}{\pt x_i}
 		= \frac{3}{2\e}x_i - \frac{1}{2\e^3}|x|^2x_i, \quad
 		\frac{\partial^2 \psi_\e}{\partial x_i\partial x_j}
 		= \delta_{ij}\left(\frac{3}{2\e} - \frac{1}{2\e^3}|x|^2\right) - \frac{1}{\e^3}x_ix_j
 	\end{equation}
 	on $B_\e$, and
 	\begin{equation}\label{12.18.2}
 		\f{\pt \psi_\e}{\pt x_i} = |x|^{-1}x_i, \quad \frac{\partial^2\psi_\e}{\partial x_i\partial x_j} = \delta_{ij}|x|^{-1} - x_ix_j|x|^{-3}
 	\end{equation}
 	on $\R^N - B_\e$ (and in particular on $\Om - B_\e$). Here and in what follows, $\delta_{ij}$, $\delta^{ij}$, and $\delta_i^j$ denote the Kronecker delta, which equals $1$ if $i=j$ and $0$ if $i \neq j$.	
 \end{remark}

Denote
\begin{equation}\label{11.14.1}
	w_\e(x) = (\psi_\e(x))^\al, \quad x \in \Omega.
\end{equation}
Moreover, for $\e = 0$, we adopt the convention
\begin{equation}\label{06.19.5}
	w_0(x) = w(x), \quad x \in \Om. 
\end{equation}
For $0<\e<R_0$, Lemma \ref{12.17.L1} yields $w_\e\in C^{2,1}(\ol\Om)$ and $w_\e\ge(3\e/8)^\al>0$. For such $\e$ we have
\begin{equation}\label{11.25.1}
	\f{\pt w_\e}{\pt x_i} = \al \psi_\e^{\al-1}\f{\pt \psi_\e}{\pt x_i} = \al w_\e \psi_\e^{-1}\f{\pt\psi_\e}{\pt x_i}, \mbox{ for } i = 1, \dots, N,
\end{equation}
and $x\cdot\nabla w_\e\le\al w_\e$ since $s\eta_\e'(s)\le\eta_\e(s)$ by the proof of Lemma \ref{12.17.L1}.

For each $\e \in (0, R_0)$, replacing $w$ with $w_\e$ in Section \ref{S2}, we define the corresponding Hilbert spaces
\begin{equation*}
	H_0^1(\Om;w_\e), \quad H^1(\Om;w_\e), \quad H_{\Ga_1}^1(\Om;w_\e),   \text{ and }   H^2(\Omega; w_\e).
\end{equation*}
Since $w_\e \in C^{2,1}(\ol\Om)$ is strictly positive and bounded from above and below on $\ol\Om$, it follows that (with equivalent norms)
\begin{equation*}
	H_0^1(\Omega; w_\e) = H_0^1(\Omega), \quad H_{\Ga_1}^1(\Om;w_\e) = H_{\Ga_1}^1(\Om), \quad H^1(\Omega; w_\e) = H^1(\Omega),
\end{equation*}
which in turn implies $H^{-1}(\Omega; w_\e) = H^{-1}(\Omega)$ and $H_{\Ga_1}^{-1}(\Om;w_\e) = H_{\Ga_1}^{-1}(\Om)$, while
\begin{equation*}
	H^2(\Omega; w_\e) = \left\{u \in H^1(\Om) \colon \Div(w_\e\nabla u) \in L^2(\Om)\right\} = \left\{u \in H^1(\Om) \colon \Delta u \in L^2(\Om)\right\}.
\end{equation*}
Denote 
\begin{equation}\label{02.13.2}
	\mcA_\e u = -\Div(w_\e\nabla u).
\end{equation}
For $0<\e<R_0$ the homogeneous mixed realization in $H$
has domain
\[
\begin{aligned}
	D(\mcA_\e)=\{u\in H^1_{\Ga_1}(\Om):\ &\text{there exists }g\in H
	\text{ such that}\\
	&\int_\Om w_\e\nabla u\cdot\nabla\psi\,\df x=(g,\psi)_H
	\quad\text{for every }\psi\in H^1_{\Ga_1}(\Om)\}.
\end{aligned}
\]
Here $\mcA_\e u=g$. This is the weak formulation with zero Neumann datum on $\Ga_0$. The damped wave generator introduced below imposes a velocity-dependent boundary condition.

\begin{lemma}\label{08.16.L2}
	For every $\e \in (0,R_0)$ and every $z \in H_0^1(\Omega;w_\e)$, we have
	\begin{equation}\label{08.20.1}
		(N+\al-2)^2\int_\Om \psi_\e^{\al-2}z^2\df x \leq 4\int_\Om \psi_\e^\al |\nabla z|^2\df x.
	\end{equation}
	Furthermore,
	\begin{equation}\label{08.31.10}
		\int_\Om z^2\df x \leq \f{4M^{2-\al}}{(N+\al-2)^2}\int_\Om \psi_\e^\al |\nabla z|^2\df x.
	\end{equation}
\end{lemma}

\begin{proof}
	Note that $H_0^1(\Om;w_\e) = H_0^1(\Om) \s  H_0^1(\Om;w)$ since $w(x) = |x|^\al$ is bounded on $\Om$. By Lemma \ref{12.17.L1}, we have $|x| \leq \psi_\e(x)$ for all $x \in \Om$. Since $\al - 2 < 0 < \al$, it follows from Lemma \ref{08.15.L1} that for every $z \in H_0^1(\Om;w_\e)$,
	\begin{equation*}
		\begin{split}
			(N+\al-2)^2\int_\Om \psi_\e^{\al-2}z^2\df x
			&\leq (N+\al-2)^2\int_\Om |x|^{\al-2} z^2\df x\\
			&\leq 4\int_\Om |x|^\al |\nabla z|^2\df x \leq 4\int_\Om \psi_\e^\al |\nabla z|^2\df x,
		\end{split}
	\end{equation*}
	which establishes \eqref{08.20.1}. Moreover, since $\psi_\e(x) \leq \max\{\e, |x|\} < M$ on $\Om$ and $2 - \al > 0$, we have $1 \leq M^{2-\al}\psi_\e^{\al-2}$, which together with \eqref{08.20.1} immediately yields \eqref{08.31.10}.
\end{proof}

\begin{lemma}\label{06.18.L1}
	For each $\e \in (0,R_0)$, the following assertions hold:
	
	(i) The embeddings $H_0^1(\Om;w_\e) \hra L^2(\Om)$ and $H_{\Ga_1}^1(\Om;w_\e) \hra L^2(\Om)$ are compact. 
		
	(ii) There exists a positive constant $C_P$, depending only on $\al$, $\Ga_1$, and $\Om$ (and independent of $\e \in (0,R_0)$), such that
		\begin{equation*}
			\int_\Om u^2\df x \leq C_P\int_\Om w_\e|\nabla u|^2\df x
		\end{equation*}
		for all $u \in H_{\Ga_1}^1(\Om;w_\e)$.  
\end{lemma}

\begin{proof}
	\textup{(i)} Since $H_0^1(\Omega; w_\e) = H_0^1(\Omega)$ and $H_{\Ga_1}^{1}(\Om;w_\e) = H_{\Ga_1}^1(\Om)$ with equivalent norms, the compactness of the embeddings $H_0^1(\Om;w_\e) \hra L^2(\Om)$ and $H_{\Ga_1}^1(\Om;w_\e) \hra L^2(\Om)$ follows directly from the classical Rellich-Kondrachov theorem.
	
	\textup{(ii)} Let $u \in H_{\Ga_1}^1(\Om;w_\e)$. Since $w_\e(x) \geq w(x)$ for all $x \in \Om$, we have
	\begin{equation*}
		\int_\Om w|\nabla u|^2\df x \leq \int_\Om w_\e |\nabla u|^2\df x < +\iy.
	\end{equation*}
	Moreover, since $H_{\Ga_1}^1(\Om) \s  H_{\Ga_1}^1(\Om;w)$ (as $w$ is bounded on $\Om$), it follows that $u \in H_{\Ga_1}^1(\Om;w)$. Applying Lemma \ref{06.09.L2} directly to $u$, we obtain
	\begin{equation*}
		\int_\Om u^2\df x \leq C_P\int_\Om w|\nabla u|^2\df x \leq C_P\int_\Om w_\e |\nabla u|^2\df x,
	\end{equation*}
	where $C_P > 0$ is the constant from Lemma \ref{06.09.L2}, which is independent of $\e \in (0,R_0)$. This establishes \textup{(ii)} and completes the proof.
\end{proof}

\begin{remark}\label{06.19.R3}
	For $0\le\e<R_0$ equip $H^1_{\Ga_1}(\Om;w_\e)$ with the norm
	\[
	\|u\|_{H^1_{\Ga_1}(\Om;w_\e)}^2
	=\int_\Om w_\e|\nabla u|^2\,\df x .
	\]
	Lemmas \ref{06.09.L2} and \ref{06.18.L1} give equivalence
	with the full weighted norm. Since $w_\e\ge w$, the embedding
	into $V$ has norm at most one. In particular, for every such
	$\e$ we have
	\[
	\|u\|_H\le\sqrt{C_P}\|u\|_{H^1_{\Ga_1}(\Om;w_\e)},\qquad
	\|\ga u\|_{L^2(\pt\Om)}\le C\|u\|_{H^1_{\Ga_1}(\Om;w_\e)}
	\]
	with constants independent of $\e$, by Remark \ref{06.10.R1}.
	We use the corresponding dual norms.
\end{remark}

\subsection{Energy solutions for approximate equations}\label{S3.2}

For any fixed $T > 0$, we set
\begin{equation}\label{12.11.5}
	V_\e = H_{\Ga_1}^1(\Om;w_\e), \quad V_\e' = H_{\Ga_1}^{-1}(\Om;w_\e), 
\end{equation}
and define the symmetric bilinear form $a_\e \colon V_\e \ts V_\e \ra \R$ by
\begin{equation}\label{12.11.6}
	a_\e(u,v) = \int_\Om w_\e\nabla u \cdot \nabla v \df x, \text{ for all } u,v \in V_\e. 
\end{equation}

\begin{definition}\label{06.18.D1}
	Adopt the notation in \eqref{12.11.1}, \eqref{12.11.5}, and \eqref{12.11.6}. Given $\vp_\e^0 \in V_\e$, $\vp_\e^1 \in H$, and $f_\e \in L^2(Q)$, an energy solution to the approximate inhomogeneous problem
	\begin{equation}\label{06.18.5}
		\begin{cases}
			\partial_{tt}\varphi_\e - \Div(w_\e \nabla \varphi_\e) = f_\e, & \text{in } Q, \\
			w_\e\f{\pt \vp_\e}{\pt \nu} = -\be(x) \pt_t\vp_\e, & \text{on } \Sigma_0,\\
			\varphi_\e = 0, & \text{on } \Sigma_1, \\
			\varphi_\e(0) = \varphi_\e^0,  \pt_t\vp_\e(0) = \vp_\e^1, & \text{in } \Omega,
		\end{cases}
	\end{equation}
	is a function
	\begin{equation*}
		\vp_\e \in C([0,T]; V_\e) \cap C^1([0,T]; H)
	\end{equation*}
	such that $q_\e := \pt_t(\sqrt{\be}\ga \vp_\e) \in L^2(\Sigma_0)$ (in the sense of $\mcD'(\Sigma_0)$), $\pt_{tt}\vp_\e \in L^2(0,T; V_\e')$, and for all $ v \in V_\e$  and a.e.~$ t \in (0,T)$,
	\begin{equation}\label{12.11.7}
		\lgl  \pt_{tt}\vp_\e, v \rg_{V_\e', V_\e} + a_\e(\vp_\e, v) + (\sqrt{\be}q_\e, \ga v)_{L^2(\Ga_0)} = (f_\e, v)_H, 
	\end{equation}
	with $\vp_\e(0) = \vp_\e^0$ in $V_\e$ and $\pt_t\vp_\e(0) = \vp_\e^1$ in $H$. In particular, the boundary term $\sqrt{\be}\pt_t\vp_\e$ on $\Sigma_0$ is understood as $q_\e = \pt_t(\sqrt{\be}\ga\vp_\e)$, which does not require a spatial trace for $\pt_t\vp_\e \in H$.
\end{definition}

\begin{remark}\label{12.11.R1}
	Consistent with the convention $w_0 = w$ in \eqref{06.19.5}, we set $V_0 := V$, $V_0' := V'$, and $a_0 := a$. Henceforth, for $\e = 0$ (with data $(\vp_0^0, \vp_0^1, f_0) = (\vp^0, \vp^1, f)$), the approximate problem \eqref{06.18.5} and Definition \ref{06.18.D1} reduce directly to the original problem \eqref{06.13.2} and Definition \ref{06.13.D1}, respectively.
\end{remark}

\begin{theorem}\label{06.18.T1}
	For every $\e \in [0,R_0)$ and every admissible triple of data $(\vp_\e^0, \vp_\e^1, f_\e) \in V_\e \ts H \ts L^2(Q)$, there exists a unique energy solution $\vp_\e$ to \eqref{06.18.5}. Moreover, $\vp_\e$ satisfies the energy identity
	\begin{equation}\label{12.11.8}
		E_\e(t) + \int_s^t \|q_\e(\tau)\|_{L^2(\Ga_0)}^2 \df \tau = E_\e(s) + \int_s^t (f_\e(\tau), \pt_t\vp_\e(\tau))_H \df \tau, \text{ for all } 0 \leq s \leq t \leq T, 
	\end{equation}
	where the approximate total energy $E_\e(t)$ is defined by
	\begin{equation}\label{12.11.11}
		E_\e(t) = \f{1}{2}\left(\|\pt_t\vp_\e(t)\|_{H}^2 + a_\e(\vp_\e(t),\vp_\e(t))\right). 
	\end{equation}
	In particular, 
	\begin{equation}\label{12.11.10}
		\sup_{t\in [0,T]} E_\e(t) + \|q_\e\|_{L^2(\Sigma_0)}^2 + \|\pt_{tt}\vp_\e\|_{L^2(0,T; V_\e')}^2 \leq C\left(E_\e(0) + \|f_\e\|_{L^2(Q)}^2\right), 
	\end{equation}
	where the positive constant $C$ depends only on $\al$, $\Ga_1$, $\Om$, $R_0$, and $T$ (and is independent of $\e \in [0,R_0)$). Furthermore, since $w_\e = w$ on $\pt\Om$, the normal flux on $\Sigma_0$, understood in the weak space-time sense, satisfies
	\begin{equation}\label{12.11.12}
		w\f{\pt\vp_\e}{\pt\nu} = -\sqrt{\be}q_\e  \text{ on } \Sigma_0, \qquad \left\|\f{\pt \vp_\e}{\pt\nu}\right\|_{L^2(\Sigma_0)}^2 \leq \|\be\|_{L^\iy(\Ga_0)}(8R_0)^{-2\al} \|q_\e\|_{L^2(\Sigma_0)}^2,
	\end{equation}
	and consequently $\f{\pt \vp_\e}{\pt\nu} \in L^2(\Sigma_0)$. Finally, when $f_\e = 0$, the energy $E_\e(t)$ is nonincreasing in time, so the solution operators form contractions on $V_\e \ts H$ endowed with the energy norm.
\end{theorem}

\begin{proof}
We apply the Lumer--Phillips theorem \cite[Chapter~1, Section~4]{Pazy} on the energy space $\mcH_\e:=V_\e\times H$ with inner product
	\begin{equation*}
		\big((u_1,v_1),(u_2,v_2)\big)_{\mathcal{H}_\e} = a_\e(u_1,u_2) + (v_1,v_2)_H, \text{ for all } (u_1,v_1), (u_2,v_2) \in \mathcal{H}_\e.
	\end{equation*}
	By Lemma \ref{06.09.L2} and Lemma \ref{06.18.L1}, the induced norm $\|(u,v)\|_{\mathcal{H}_\e} = \big(a_\e(u,u) + \|v\|_H^2\big)^{\f{1}{2}}$ is equivalent to the standard product norm on $V_\e \ts H$.
	
	Define the unbounded linear operator $\mf{A}_\e \colon D(\mf{A}_\e) \s  \mc{H}_\e \ra \mc{H}_\e$ by
	\begin{equation}\label{12.12.2}
		\mf{A}_\e(u,v) = \big(v, \Div(w_\e\nabla u)\big)
	\end{equation}
	with domain
	\begin{equation*}
		D(\mf{A}_\e) = \left\{(u,v) \in V_\e \ts V_\e \colon \Div(w_\e\nabla u) \in H \text{ and } w_\e\f{\pt u}{\pt\nu} = -\be \ga v \text{ on } \Ga_0\right\},
	\end{equation*}
	where the condition $\Div(w_\e\nabla u) \in H$ together with the boundary flux condition on $\Ga_0$ is understood in the weak variational sense that
	\begin{equation}\label{12.11.13}
		-(\Div(w_\e\nabla u), \psi)_H = a_\e(u,\psi) + (\be \ga v, \ga \psi)_{L^2(\Ga_0)}, \text{ for all } \psi \in V_\e.
	\end{equation}
	
	\emph{Step 1}.  Dissipativity and maximality of $\mf{A}_\e$.
	
	For any $U = (u,v) \in D(\mf{A}_\e)$, taking $\psi = v \in V_\e$ in \eqref{12.11.13} and using the symmetry of $a_\e$, we obtain
	\begin{equation*}
		(\mf{A}_\e U, U)_{\mathcal{H}_\e} = a_\e(v,u) + (\Div(w_\e\nabla u), v)_H = -(\be \ga v, \ga v)_{L^2(\Ga_0)} = -\|\sqrt{\be}\ga v\|_{L^2(\Ga_0)}^2 \leq 0,
	\end{equation*}
	which shows that $\mf{A}_\e$ is dissipative.
	
	Next, let $(g_1, g_2) \in \mathcal{H}_\e = V_\e \ts H$ be arbitrary. To solve $(I - \mf{A}_\e)(u,v) = (g_1, g_2)$ in $D(\mf{A}_\e)$, we set $v = u - g_1 \in V_\e$ and seek $u \in V_\e$ satisfying
	\begin{equation*}
		(u, \psi)_H + a_\e(u,\psi) + (\be \ga u, \ga \psi)_{L^2(\Ga_0)} = (g_1 + g_2, \psi)_H + (\be \ga g_1, \ga \psi)_{L^2(\Ga_0)}, \text{ for all } \psi \in V_\e.
	\end{equation*}
	Since $\ga \colon V_\e \ra L^2(\Ga_0)$ is bounded (by Remark \ref{06.10.R1} and Remark \ref{06.19.R3}) and $\be \geq 0$ on $\Ga_0$, the left-hand side defines a continuous, coercive bilinear form on $V_\e$, while the right-hand side defines a continuous linear functional on $V_\e$. By the Lax-Milgram theorem, there exists a unique $u \in V_\e$ solving this variational equation. Setting $v = u - g_1 \in V_\e$, the variational equation above rewrites as
	\begin{equation*}
		a_\e(u,\psi) + (\be \ga v, \ga \psi)_{L^2(\Ga_0)} = -(u - g_1 - g_2, \psi)_H, \text{ for all } \psi \in V_\e.
	\end{equation*}
	Testing with $\psi \in C_0^\iy(\Om) \s  V_\e$ gives $\Div(w_\e\nabla u) = u - g_1 - g_2 \in H$ in $\mcD'(\Om)$, and comparing the resulting identity with \eqref{12.11.13} confirms that $w_\e\f{\pt u}{\pt\nu} = -\be \ga v$ on $\Ga_0$ in the weak sense.
Hence $(u,v)\in D(\mf A_\e)$ and $I-\mf A_\e$ is onto. For completeness let $Y\perp D(\mf A_\e)$ and choose $U\in D(\mf A_\e)$ with $(I-\mf A_\e)U=Y$. Then $0=(Y,U)_{\mcH_\e}\ge\|U\|_{\mcH_\e}^2$, whence $U=Y=0$. Thus the domain is dense. By the Lumer--Phillips theorem $\mf A_\e$ generates a contraction semigroup $\{S_\e(t)\}_{t\ge0}$ on $\mcH_\e$.
	
	\emph{Step 2}. Existence and energy identity for smooth data.
	
Suppose first that $(\vp_\e^0, \vp_\e^1) \in D(\mf{A}_\e)$ and $f_\e \in C^1([0,T]; H)$. By \cite[Theorem~7.10]{Brezis} applied to $-\mf A_\e$ with forcing $(0,f_\e)$, the mild solution $U_\e(t) := (\vp_\e(t), \pt_t\vp_\e(t))$ belongs to $C^1([0,T]; \mathcal{H}_\e) \cap C([0,T]; D(\mf{A}_\e))$ and solves $\f{\df}{\df t}U_\e(t) = \mf{A}_\e U_\e(t) + (0, f_\e(t))$ with $U_\e(0) = (\vp_\e^0, \vp_\e^1)$. In particular, $\vp_\e \in C^1([0,T]; V_\e) \cap C^2([0,T]; H)$, so $q_\e := \pt_t(\sqrt{\be}\ga\vp_\e) = \sqrt{\be}\ga(\pt_t\vp_\e) \in C([0,T]; L^2(\Ga_0)) \s  L^2(\Sigma_0)$, and \eqref{12.11.13} yields \eqref{12.11.7} for every $t \in [0,T]$. Taking the $\mathcal{H}_\e$-inner product of $\f{\df}{\df t}U_\e(\tau) = \mf{A}_\e U_\e(\tau) + (0, f_\e(\tau))$ with $U_\e(\tau)$ and integrating over $[s,t] \subset [0,T]$, we obtain
	\begin{equation}\label{12.11.14}
		E_\e(t) + \int_s^t \|q_\e(\tau)\|_{L^2(\Ga_0)}^2 \df \tau = E_\e(s) + \int_s^t (f_\e(\tau), \pt_t\vp_\e(\tau))_H \df \tau, \text{ for all } 0 \leq s \leq t \leq T.
	\end{equation}
	
	\emph{Step 3}. Density argument and a priori estimates.
	
For general data $(\vp_\e^0, \vp_\e^1) \in \mathcal{H}_\e$ and $f_\e \in L^2(Q) \cong L^2(0,T; H)$, choose sequences $$\{(\vp_{\e,n}^0, \vp_{\e,n}^1)\}_{n\geq 1} \s  D(\mf{A}_\e)$$ and $\{f_{\e,n}\}_{n\geq 1} \s  C^1([0,T]; H)$ such that $(\vp_{\e,n}^0, \vp_{\e,n}^1) \ra (\vp_\e^0, \vp_\e^1)$ in $\mathcal{H}_\e$ and $f_{\e,n} \ra f_\e$ in $L^2(0,T; H)$ as $n \ra \iy$. Let $\vp_{\e,n}$ be the corresponding classical solution from Step 2. Applying \eqref{12.11.14} with $s=0$ to the difference $\vp_{\e,n} - \vp_{\e,m}$ and using Young's and Gronwall's inequalities, we find that
	\begin{equation*}
		\sup_{t\in [0,T]} \|\vp_{\e,n}(t) - \vp_{\e,m}(t)\|_{V_\e}^2 + \sup_{t\in [0,T]} \|\pt_t\vp_{\e,n}(t) - \pt_t\vp_{\e,m}(t)\|_H^2 + \|q_{\e,n} - q_{\e,m}\|_{L^2(\Sigma_0)}^2 \ra 0
	\end{equation*}
	as $n,m \ra \iy$. Thus, there exist $\vp_\e \in C([0,T]; V_\e) \cap C^1([0,T]; H)$ and $q_\e \in L^2(\Sigma_0)$ such that $\vp_{\e,n} \ra \vp_\e$ in $C([0,T]; V_\e) \cap C^1([0,T]; H)$ and $q_{\e,n} \ra q_\e$ in $L^2(\Sigma_0)$. Passing to the limit in the distributional identity $\iint_{\Sigma_0} q_{\e,n}\eta \df S\df t = -\iint_{\Sigma_0} \sqrt{\be}(\ga\vp_{\e,n})\pt_t\eta \df S\df t$ ($\eta \in C_0^\iy(\Sigma_0)$) gives $q_\e = \pt_t(\sqrt{\be}\ga\vp_\e)$ in $\mcD'(\Sigma_0)$. Similarly, passing to the limit in \eqref{12.11.7} and \eqref{12.11.14} yields \eqref{12.11.7} (which in turn implies $\pt_{tt}\vp_\e \in L^2(0,T; V_\e')$) and the energy identity \eqref{12.11.8}, as well as the contraction property when $f_\e = 0$.
	
	To prove the uniform estimate \eqref{12.11.10}, setting $s=0$ in \eqref{12.11.8} and applying Cauchy-Schwarz, Young's, and Gronwall's inequalities yield
	\begin{equation*}
		\sup_{t\in [0,T]} E_\e(t) + \|q_\e\|_{L^2(\Sigma_0)}^2 \leq C_1\left(E_\e(0) + \|f_\e\|_{L^2(Q)}^2\right),
	\end{equation*}
where $C_1 > 0$ depends only on $T$. Moreover, since $w_\e(x) \geq w(x)$ on $\Om$, Remark \ref{06.19.R3} and Remark \ref{06.10.R1} imply that the trace operator $\ga \colon V_\e \ra L^2(\Ga_0)$ satisfies $\|\ga v\|_{L^2(\Ga_0)} \leq \|\ga\|_{\mathcal{L}(V, L^2(\pt\Om))} \|v\|_{V_\e}$ for all $v \in V_\e$, with a norm bound independent of $\e \in [0,R_0)$. Using \eqref{12.11.7} and Remark \ref{06.19.R3}, we obtain for all $v \in V_\e$ with $\|v\|_{V_\e} \leq 1$,
	\begin{equation*}
		\big|\lgl  \pt_{tt}\vp_\e(t), v \rg_{V_\e', V_\e}\big| \leq \|f_\e(t)\|_H \|v\|_H + \|\vp_\e(t)\|_{V_\e}\|v\|_{V_\e} + \|\be\|_{L^\iy(\Ga_0)}^{\f{1}{2}} \|q_\e(t)\|_{L^2(\Ga_0)} \|\ga v\|_{L^2(\Ga_0)},
	\end{equation*}
	and squaring and integrating over $(0,T)$ gives \eqref{12.11.10} with $C > 0$ independent of $\e \in [0,R_0)$.
	
	\emph{Step 4}. Weak normal flux and uniqueness.
	
Use space-time coordinates $(x,t)$ and set
$J=(w_\e\nabla\vp_\e,-\pt_t\vp_\e)$. Since $w_\e$ is bounded,
$J\in L^2(Q;\R^{N+1})$ and $\Div_{x,t}J=-f_\e\in L^2(Q)$.
Thus $J$ has a weak normal trace on $\pt Q$.
For $\eta\in C_c^\infty(\Sigma_0)$ choose a smooth lifting
$\Psi$ vanishing near the other faces of $\pt Q$.
The Green formula and \eqref{12.11.7} give
\[
\begin{aligned}
	\lgl J\cdot n_Q,\eta\rg
	&=\int_0^T\!\big[a_\e(\vp_\e,\Psi)
	-(\pt_t\vp_\e,\pt_t\Psi)_H-(f_\e,\Psi)_H\big]\,\df t\\
	&=-\iint_{\Sigma_0}\sqrt{\be}\,q_\e\eta\,\df S\,\df t .
\end{aligned}
\]
The expression depends only on $\eta$. On the lateral face, $n_Q=(\nu,0)$, so $w_\e\pt_\nu\vp_\e=-\sqrt{\be}\,q_\e$ in distributions on $\Sigma_0$. As $w_\e=w\ge(8R_0)^\al$ there, we obtain
	\begin{equation*}
		\left\|\f{\pt\vp_\e}{\pt\nu}\right\|_{L^2(\Sigma_0)}^2 = \iint_{\Sigma_0} \f{\be(x)}{|x|^{2\al}} |q_\e|^2 \df S\df t \leq \|\be\|_{L^\iy(\Ga_0)}(8R_0)^{-2\al} \|q_\e\|_{L^2(\Sigma_0)}^2,
	\end{equation*}
which gives \eqref{12.11.12} and $\f{\pt\vp_\e}{\pt\nu} \in L^2(\Sigma_0)$. Finally, let $\vp_\e$ and $\wt\vp_\e$ be two energy solutions corresponding to the same data, and set
	\[
	z=\vp_\e-\wt\vp_\e,\qquad
	g=\sqrt{\be}\ga z,\qquad
	Z(t)=\int_0^t z(s)\df s.
	\]
Then $z\in C([0,T];V_\e)\cap C^1([0,T];H)$, $g\in H^1(0,T;L^2(\Ga_0))$, and $Z\in C^1([0,T];V_\e)$. The initial conditions give $z(0)=0$ in $V_\e$, $\pt_tz(0)=0$ in $H$, and $g(0)=0$ in $L^2(\Ga_0)$. Integrating the difference of \eqref{12.11.7} from $0$ to $t$ in $V_\e'$, we obtain
	\[
	(\pt_tz(t),\xi)_H+a_\e(Z(t),\xi)
	+(g(t),\sqrt{\be}\ga\xi)_{L^2(\Ga_0)}=0
	\]
for every $\xi\in V_\e$ and every $t\in[0,T]$. Taking $\xi=z(t)$ is legitimate. Since $\pt_tZ=z$ and $\sqrt{\be}\ga z=g$, it follows that
	\[
	\frac{\df}{\df t}
	\left[\frac12\|z(t)\|_H^2
	+\frac12a_\e(Z(t),Z(t))\right]
	=-\|g(t)\|_{L^2(\Ga_0)}^2.
	\]
Integrating in time and using $z(0)=Z(0)=0$ yields
	\[
	\frac12\|z(t)\|_H^2
	+\frac12a_\e(Z(t),Z(t))
	+\int_0^t\|g(s)\|_{L^2(\Ga_0)}^2\df s=0.
	\]
All terms are nonnegative, so $z(t)=0$ for all $t\in[0,T]$. Thus the energy solution is unique. Every energy solution coincides with the solution constructed in Step 3 and therefore satisfies \eqref{12.11.8}. This completes the proof.
\end{proof}

\begin{proposition}\label{06.19.P1}
	Let $\e \in [0,R_0)$, and let $\vp_\e^0 \in V_\e$, $\vp_\e^1 \in H$, and $f_\e \in L^2(Q)$. Then the energy solution $\vp_\e$ to \eqref{06.18.5} associated with $(\vp_\e^0,\vp_\e^1,f_\e)$ is equivalently characterized in the larger class
	\begin{equation}\label{06.19.11}
		\vp_\e \in L^2(0,T; V_\e) \cap H^1(0,T; H), \text{ with } q_\e := \pt_t(\sqrt{\be}\ga\vp_\e) \in L^2(\Sigma_0)
	\end{equation}
	by the variational identity
	\begin{equation}\label{06.19.12}
		\begin{split}
			&\int_0^T \left[(\vp_\e, \pt_{tt}\psi)_H + a_\e(\vp_\e,\psi) + (\sqrt{\be}q_\e, \ga\psi)_{L^2(\Ga_0)}\right] \df t \\
			&= \int_0^T (f_\e,\psi)_H \df t + (\vp_\e^1, \psi(0))_H - (\vp_\e^0, \pt_t\psi(0))_H
		\end{split}
	\end{equation}
	for every test function $\psi \in C^2([0,T]; V_\e)$ satisfying $\psi(T) = \pt_t\psi(T) = 0$. 
\end{proposition}

\begin{proof}
	{\it Necessity}.  Suppose first that $\vp_\e \in C([0,T]; V_\e) \cap C^1([0,T]; H)$ is the energy solution to \eqref{06.18.5} in the sense of Definition \ref{06.18.D1}. Clearly, $\vp_\e$ belongs to the class \eqref{06.19.11} with $q_\e := \pt_t(\sqrt{\be}\ga\vp_\e) \in L^2(\Sigma_0)$. Let $\psi \in C^2([0,T]; V_\e)$ satisfy $\psi(T) = \pt_t\psi(T) = 0$. Taking $v = \psi(t)$ in \eqref{12.11.7} and integrating over $t \in (0,T)$, we obtain
	\begin{equation}\label{12.11.15}
		\begin{split} 
		&\int_0^T \lgl  \pt_{tt}\vp_\e(t), \psi(t) \rg_{V_\e', V_\e} \df t + \int_0^T \left[a_\e(\vp_\e(t),\psi(t)) + (\sqrt{\be}q_\e(t), \ga\psi(t))_{L^2(\Ga_0)}\right] \df t \\
		&= \int_0^T (f_\e(t),\psi(t))_H \df t.
		\end{split} 
	\end{equation}
	Since $\vp_\e \in C^1([0,T]; H)$ with $\pt_{tt}\vp_\e \in L^2(0,T; V_\e')$ and $\psi \in C^2([0,T]; V_\e)$ with $\psi(T) = \pt_t\psi(T) = 0$, integrating by parts twice in time yields
	\begin{equation*}
		\begin{split}
			\int_0^T \lgl  \pt_{tt}\vp_\e(t), \psi(t) \rg_{V_\e', V_\e} \df t
			&= \Big[(\pt_t\vp_\e(t), \psi(t))_H\Big]_0^T - \int_0^T (\pt_t\vp_\e(t), \pt_t\psi(t))_H \df t \\
			&= -(\vp_\e^1, \psi(0))_H - \Big[(\vp_\e(t), \pt_t\psi(t))_H\Big]_0^T + \int_0^T (\vp_\e(t), \pt_{tt}\psi(t))_H \df t \\
			&= \int_0^T (\vp_\e(t), \pt_{tt}\psi(t))_H \df t - (\vp_\e^1, \psi(0))_H + (\vp_\e^0, \pt_t\psi(0))_H.
		\end{split}
	\end{equation*}
	Substituting this identity into \eqref{12.11.15} and rearranging the initial terms to the right-hand side immediately gives \eqref{06.19.12}.
	
	{\it Sufficiency}.  Conversely, assume that $\vp_\e$ belongs to the class \eqref{06.19.11} and satisfies \eqref{06.19.12} for every $\psi \in C^2([0,T]; V_\e)$ with $\psi(T) = \pt_t\psi(T) = 0$.
	
	\emph{Step 1}.  Distributional time derivative and variational equation.
	
	Choosing test functions of the separated form $\psi(t) = \eta(t) v$ with $\eta \in C_0^\iy(0,T)$ and $v \in V_\e$, \eqref{06.19.12} reduces to
	\begin{equation*}
		\int_0^T (\vp_\e(t), v)_H \eta''(t) \df t = \int_0^T \left[(f_\e(t), v)_H - a_\e(\vp_\e(t), v) - (\sqrt{\be}q_\e(t), \ga v)_{L^2(\Ga_0)}\right] \eta(t) \df t.
	\end{equation*}
	This means that the second-order distributional derivative $\pt_{tt}\vp_\e \in \mcD'(0,T; V_\e')$ is represented by the element $F_\e \in L^2(0,T; V_\e')$ defined for a.e. $t \in (0,T)$ by
	\begin{equation}\label{12.11.16}
		\lgl  F_\e(t), v \rg_{V_\e', V_\e} := (f_\e(t), v)_H - a_\e(\vp_\e(t), v) - (\sqrt{\be}q_\e(t), \ga v)_{L^2(\Ga_0)}, \text{ for all } v \in V_\e.
	\end{equation}
Indeed, by Remark \ref{06.19.R3} we have
	\begin{equation*}
		\big|\lgl  F_\e(t), v \rg_{V_\e', V_\e}\big| \leq C\left(\|f_\e(t)\|_H + \|\vp_\e(t)\|_{V_\e} + \|q_\e(t)\|_{L^2(\Ga_0)}\right) \|v\|_{V_\e},
	\end{equation*}
	which confirms that $\pt_{tt}\vp_\e = F_\e \in L^2(0,T; V_\e')$, and hence \eqref{12.11.7} holds for a.e. $t \in (0,T)$.
	
	\emph{Step 2}.  Verification of the initial conditions.
	
Since $\vp_\e \in H^1(0,T; H)$ and $\pt_t\vp_\e \in L^2(0,T; H) \cap H^1(0,T; V_\e')$, classical Sobolev embedding in time implies that $\vp_\e \in C([0,T]; H)$ and $\pt_t\vp_\e \in C([0,T]; V_\e')$. Now let $\psi \in C^2([0,T]; V_\e)$ be arbitrary with $\psi(T) = \pt_t\psi(T) = 0$. Integrating by parts twice in time on $\int_0^T \lgl  \pt_{tt}\vp_\e(t), \psi(t) \rg_{V_\e', V_\e} \df t$ and using \eqref{12.11.7} (i.e., $\pt_{tt}\vp_\e = F_\e$), we find
	\begin{equation*}
		\begin{split}
			&\int_0^T \left[(\vp_\e(t), \pt_{tt}\psi(t))_H + a_\e(\vp_\e(t),\psi(t)) + (\sqrt{\be}q_\e(t), \ga\psi(t))_{L^2(\Ga_0)}\right] \df t \\
			&= \int_0^T (f_\e(t),\psi(t))_H \df t + \lgl  \pt_t\vp_\e(0), \psi(0) \rg_{V_\e', V_\e} - (\vp_\e(0), \pt_t\psi(0))_H.
		\end{split}
	\end{equation*}
	Subtracting \eqref{06.19.12} from this identity yields
	\begin{equation}\label{12.11.17}
		\lgl  \pt_t\vp_\e(0) - \vp_\e^1, \psi(0) \rg_{V_\e', V_\e} - (\vp_\e(0) - \vp_\e^0, \pt_t\psi(0))_H = 0
	\end{equation}
for all admissible $\psi$. Given $\xi,\eta\in V_\e$, take $\psi(t)=\chi(t)(\xi+t\eta)$ with a smooth cutoff equal to one near $0$ and zero near $T$. Thus $\psi(0)$ and $\pt_t\psi(0)$ are independent, and density of $V_\e$ in $H$ gives $\vp_\e(0)=\vp_\e^0$ in $H$ and $\pt_t\vp_\e(0)=\vp_\e^1$ in $V_\e'$.

	\emph{Step 3}. Time continuity
	$\vp_\e\in C([0,T];V_\e)\cap C^1([0,T];H)$.
	
	Let
	$\wt\vp_\e\in C([0,T];V_\e)\cap C^1([0,T];H)$
	be an energy solution to \eqref{06.18.5}
	associated with the same data
	$(\vp_\e^0,\vp_\e^1,f_\e)$, whose existence
	is guaranteed by Theorem \ref{06.18.T1}.
	Then the difference
	\begin{equation*}
		z_\e:=\vp_\e-\wt\vp_\e
		\in L^2(0,T;V_\e)\cap H^1(0,T;H)
	\end{equation*}
	satisfies \eqref{06.19.12} with zero data
	$(0,0,0)$ and $z_\e(0)=0$ in $H$.
	
	Set $
		g_\e:=\sqrt{\be}\ga z_\e$. 
	By the trace inequality and the regularity
	assumption in \eqref{06.19.11}, we have
	\begin{equation*}
		g_\e\in H^1(0,T;L^2(\Ga_0))
		\hookrightarrow C([0,T];L^2(\Ga_0)).
	\end{equation*}
	
	We first show that $g_\e(0)=0$ in
	$L^2(\Ga_0)$. Since the weight is strictly
	positive in a neighborhood of $\pt\Om$,
	the multiplicative trace inequality yields
	\begin{equation*}
		\|\sqrt{\be}\ga z\|_{L^2(\Ga_0)}^2
		\leq C_\e\|z\|_H\|z\|_{V_\e},
		\mbox{ for all } z\in V_\e.
	\end{equation*}
Since $z_\e\in H^1(0,T;H)$ and $z_\e(0)=0$, we have
\[
\|z_\e(t)\|_H\le\sqrt{t}\,
\|\pt_t z_\e\|_{L^2(0,t;H)}.
\]
Consequently, for $0<h<T$,
	\begin{equation*}
		\begin{split}
			&\f{1}{h}\int_0^h
			\|g_\e(t)\|_{L^2(\Ga_0)}^2\df t\leq \f{C_\e}{h}\int_0^h
			\|z_\e(t)\|_H
			\|z_\e(t)\|_{V_\e}\df t\leq C_\e
			\|\pt_t z_\e\|_{L^2(0,h;H)}
			\|z_\e\|_{L^2(0,h;V_\e)}
			\ra 0
		\end{split}
	\end{equation*}
	as $h\ra0^+$. By the continuity of $g_\e$
	in $L^2(\Ga_0)$, we deduce that
	\begin{equation*}
		g_\e(0)=0 \mbox{ in }L^2(\Ga_0).
	\end{equation*}
	
	Integrating the first term of \eqref{06.19.12}
	by parts in time and using $z_\e(0)=0$,
	we obtain
	\begin{equation}\label{06.19.13}
		\begin{split}
			\int_0^T\big[
			&-(\pt_t z_\e,\pt_t\psi)_H
			+a_\e(z_\e,\psi) +(\pt_t g_\e,\sqrt{\be}\ga\psi)
			_{L^2(\Ga_0)}
			\big]\df t=0
		\end{split}
	\end{equation}
for every $\psi\in C^2([0,T];V_\e)$ satisfying $\psi(T)=\pt_t\psi(T)=0$. This identity also holds for $\psi\in H^1(0,T;V_\e)$ with $\psi(T)=0$. Indeed, choose $d_j\in C_c^\infty(0,T;V_\e)$ converging to $\pt_t\psi$ in $L^2(0,T;V_\e)$. Then $\psi_j(t)=-\int_t^T d_j(s)\,\df s$ satisfies both terminal conditions and converges to $\psi$ in $H^1(0,T;V_\e)$. Each term of \eqref{06.19.13} is continuous in this norm.
	
	For any fixed $\tau\in(0,T)$, define the
	backward time-integrated test function
	\begin{equation*}
		\psi(t):=
		\begin{cases}
			\displaystyle\int_t^\tau z_\e(s)\df s,
			& t\in[0,\tau],\\[2mm]
			0, & t\in(\tau,T].
		\end{cases}
	\end{equation*}
	Since $z_\e\in L^2(0,T;V_\e)$, we have $
		\psi\in H^1(0,T;V_\e), 
		\psi(\tau)=0$, 
	and $
		\pt_t\psi(t)=-z_\e(t) \mbox{ a.e. in }(0,\tau)$. 
	
	Taking this $\psi$ as a test function in
	\eqref{06.19.13}, we obtain
	\begin{equation*}
		\begin{split}
			\int_0^\tau\big[
			&(\pt_t z_\e,z_\e)_H
			+a_\e(z_\e,\psi)+(\pt_t g_\e,\sqrt{\be}\ga\psi)
			_{L^2(\Ga_0)}
			\big]\df t=0.
		\end{split}
	\end{equation*}
	
	Since $z_\e(0)=0$ in $H$, we have $
		\int_0^\tau(\pt_t z_\e,z_\e)_H\df t
		=\f{1}{2}\|z_\e(\tau)\|_H^2$. 
	Moreover, by the symmetry of $a_\e$,
	the identity $z_\e=-\pt_t\psi$ and
	$\psi(\tau)=0$, we obtain
	\begin{equation*}
		\begin{split}
			\int_0^\tau a_\e(z_\e,\psi)\df t
			&=-\int_0^\tau
			a_\e(\pt_t\psi,\psi)\df t =\f{1}{2}
			a_\e(\psi(0),\psi(0)).
		\end{split}
	\end{equation*}
	
	Finally, using $g_\e(0)=0$,
	$\psi(\tau)=0$ and
	$\sqrt{\be}\ga\pt_t\psi=-g_\e$,
	integration by parts in time gives
	\begin{equation*}
		\begin{split}
			&\int_0^\tau
			(\pt_t g_\e,\sqrt{\be}\ga\psi)
			_{L^2(\Ga_0)}\df t =-\int_0^\tau
			(g_\e,\sqrt{\be}\ga\pt_t\psi)
			_{L^2(\Ga_0)}\df t =\int_0^\tau
			\|g_\e(t)\|_{L^2(\Ga_0)}^2\df t.
		\end{split}
	\end{equation*}
	Combining these identities, we deduce that
	\begin{equation*}
		\begin{split}
			&\f{1}{2}\|z_\e(\tau)\|_H^2
			+\f{1}{2}a_\e(\psi(0),\psi(0)) +
			\int_0^\tau
			\|\sqrt{\be}\ga z_\e(t)\|
			_{L^2(\Ga_0)}^2\df t=0.
		\end{split}
	\end{equation*}
	Since all the terms are nonnegative,
	we obtain $z_\e(\tau)=0$ in $H$.
	By the arbitrariness of $\tau\in(0,T)$
	and the continuity of $z_\e$ in $H$,
	we conclude that $z_\e\equiv0$.
	
	Therefore,
	\begin{equation*}
		\vp_\e=\wt\vp_\e
		\in C([0,T];V_\e)\cap C^1([0,T];H),
	\end{equation*}
	with $\vp_\e(0)=\vp_\e^0$ in $V_\e$
	and $\pt_t\vp_\e(0)=\vp_\e^1$ in $H$,
	upon choosing the continuous representative.
	This completes the proof.
\end{proof}

\subsection{Approximation of the original equation}\label{S3.3}

\begin{theorem}\label{06.19.T2}
Let $N \geq 2$, $T > 0$, $\vp^0 \in H_{\Ga_1}^1(\Om)$ (see Remark \ref{06.19.R4}), $\vp^1 \in H$, and $f \in L^2(Q)$. For each $\e \in (0,R_0)$, let $\vp_\e$ be the unique energy solution to \eqref{06.18.5} associated with $(\vp^0,\vp^1,f)$, and let $\vp$ be the unique energy solution to \eqref{06.13.2} associated with $(\vp^0,\vp^1,f)$. Then, as $\e \ra 0^+$, we have
	\begin{equation*}
		\begin{split}
			\vp_\e &\ra \vp  \text{ weakly-* in } L^\iy(0,T; V), \\
			\pt_t\vp_\e &\ra \pt_t\vp  \text{ weakly-* in } L^\iy(0,T; H),\\
			\vp_\e &\ra \vp  \text{ strongly in } L^2(Q).
		\end{split}
	\end{equation*}
\end{theorem}

\begin{proof}
	We divide the proof into four steps.
	
	\emph{Step 1}.  Uniform a priori estimates and weak-* convergence.
	
	For each $\e \in (0,R_0)$, since $\vp^0 \in H_{\Ga_1}^1(\Om) = V_\e$, $\vp^1 \in H$, and $f \in L^2(Q)$, applying Theorem \ref{06.18.T1} (specifically \eqref{12.11.10} and \eqref{12.11.11}) with $(\vp_\e^0, \vp_\e^1, f_\e) = (\vp^0, \vp^1, f)$ yields
	\begin{equation*}
		\sup_{t\in [0,T]}\left(\|\vp_\e(t)\|_{V_\e}^2 + \|\pt_t\vp_\e(t)\|_{H}^2\right) + \|q_\e\|_{L^2(\Sigma_0)}^2 \leq C\left(\|\vp^0\|_{V_\e}^2 + \|\vp^1\|_{H}^2 + \|f\|_{L^2(Q)}^2\right),
	\end{equation*}
	where $q_\e=\pt_t(\sqrt{\be}\ga\vp_\e)$ and $C$ is independent
	of $\e$. Since $w_\e\le M^\al$, we have
	$\|\vp^0\|_{V_\e}^2\le M^\al\|\nabla\vp^0\|_{L^2(\Om)}^2$.
	Substituting this into the preceding estimate gives
	\begin{equation}\label{12.11.18}
		\begin{aligned}
			&\sup_{t\in[0,T]}\left(\|\vp_\e(t)\|_{V_\e}^2+
			\|\pt_t\vp_\e(t)\|_H^2\right)+\|q_\e\|_{L^2(\Sigma_0)}^2\\
			&\qquad\le C\left(\|\vp^0\|_{H^1_{\Ga_1}(\Om)}^2+
			\|\vp^1\|_H^2+\|f\|_{L^2(Q)}^2\right),
		\end{aligned}
	\end{equation}
where $C$ is independent of $\e$. By Remark \ref{06.19.R3} the same bound holds with $V$ in place of $V_\e$. Starting with any sequence $\e\to0^+$, Banach--Alaoglu compactness, separability of the preduals and the Aubin--Lions lemma, using the compact embedding from Lemma \ref{06.09.L1}, yield a subsequence, still indexed by $\e$, a function
	\begin{equation}\label{06.19.6}
		\vp_0 \in L^\iy(0,T; V) \cap W^{1,\iy}(0,T; H),
	\end{equation}
	and an element $g \in L^2(\Sigma_0)$ such that, as $\e \ra 0^+$,
	\begin{equation}\label{06.19.7}
		\begin{split}
			\vp_\e &\ra \vp_0  \text{ weakly-* in } L^\iy(0, T; V), \\
			\pt_t\vp_\e &\ra \pt_t\vp_0  \text{ weakly-* in } L^\iy(0,T; H),\\
			\vp_\e &\ra \vp_0  \text{ strongly in } L^2(Q),\\
			q_\e &\ra g  \text{ weakly in } L^2(\Sigma_0).
		\end{split}
	\end{equation}
	
	\emph{Step 2}.  Passage to the limit in the variational formulation.
	
	Let $\psi \in C^2([0,T]; H_{\Ga_1}^1(\Om))$ satisfy $\psi(T) = \pt_t\psi(T) = 0$. Since $H_{\Ga_1}^1(\Om) = V_\e$ for every $\e \in (0,R_0)$, Proposition \ref{06.19.P1} implies that
	\begin{equation}\label{06.19.14}
		\begin{split}
			&\int_0^T \left[(\vp_\e(t), \pt_{tt}\psi(t))_H + a_\e(\vp_\e(t),\psi(t)) + (\sqrt{\be}q_\e(t), \ga\psi(t))_{L^2(\Ga_0)}\right] \df t \\
			&= \int_0^T (f(t),\psi(t))_H \df t + (\vp^1, \psi(0))_H - (\vp^0, \pt_t\psi(0))_H. 
		\end{split}
	\end{equation}
Put $b_\e=w_\e-w$. Then $0\le b_\e\le w_\e$,
$b_\e=0$ outside $B_\e$, and $b_\e\le\e^\al$ on $B_\e$.
By Cauchy--Schwarz and \eqref{12.11.18},
\[
\begin{aligned}
	&\left|\int_0^T
	[a_\e(\vp_\e,\psi)-a(\vp_\e,\psi)]\,\df t\right|\\
	&\quad\le
	\left(\iint_Q b_\e|\nabla\vp_\e|^2\,\df x\,\df t\right)^{1/2}
	\left(\iint_Q b_\e|\nabla\psi|^2\,\df x\,\df t\right)^{1/2}\\
	&\quad\le \sqrt{T}\sup_{0\le t\le T}\|\vp_\e(t)\|_{V_\e}
	\e^{\al/2}\|\nabla\psi\|_{L^2(Q)}\longrightarrow0 .
\end{aligned}
\]
Combining this with \eqref{06.19.7} and \eqref{06.19.14} gives	
\begin{equation}\label{06.19.15}
		\begin{split}
			&\int_0^T \left[(\vp_0(t), \pt_{tt}\psi(t))_H + a(\vp_0(t),\psi(t)) + (\sqrt{\be}g(t), \ga\psi(t))_{L^2(\Ga_0)}\right] \df t \\
			&= \int_0^T (f(t),\psi(t))_H \df t + (\vp^1, \psi(0))_H - (\vp^0, \pt_t\psi(0))_H
		\end{split}
	\end{equation}
	for all $\psi \in C^2([0,T]; H_{\Ga_1}^1(\Om))$ with $\psi(T) = \pt_t\psi(T) = 0$.
	
	\emph{Step 3}.  Identification of the boundary limit $g = \pt_t(\sqrt{\be}\ga\vp_0)$.
		
	For any $\eta \in C_0^\iy(\Sigma_0)$, by the definition of $q_\e = \pt_t(\sqrt{\be}\ga\vp_\e)$ in $\mcD'(\Sigma_0)$, we have
	\begin{equation*}
		\iint_{\Sigma_0} q_\e \eta \df S\df t = -\iint_{\Sigma_0} \sqrt{\be}(\ga\vp_\e) \pt_t\eta \df S\df t.
	\end{equation*}
	Since the trace operator $\ga \colon V \ra L^2(\Ga_0)$ is bounded linear (by Remark \ref{06.10.R1}), the weak-* convergence $\vp_\e \ra \vp_0$ in $L^\iy(0,T; V)$ implies $\ga\vp_\e \ra \ga\vp_0$ weakly in $L^2(\Sigma_0)$. Passing to the limit as $\e \ra 0^+$ using \eqref{06.19.7}, we obtain
	\begin{equation*}
		\iint_{\Sigma_0} g \eta \df S\df t = -\iint_{\Sigma_0} \sqrt{\be}(\ga\vp_0) \pt_t\eta \df S\df t, \text{ for all } \eta \in C_0^\iy(\Sigma_0),
	\end{equation*}
	which proves directly that
	\begin{equation}\label{06.19.17}
		g = \pt_t(\sqrt{\be}\ga\vp_0) \in L^2(\Sigma_0)  \text{ in } \mcD'(\Sigma_0).
	\end{equation}
	
	\emph{Step 4}. Density of test functions and uniqueness of the limit.
	
Let $\psi\in C^2([0,T];V)$ satisfy $\psi(T)=\pt_t\psi(T)=0$. By Remark \ref{06.19.R4}, we may choose continuous functions $F_j$ with values in $H^1_{\Ga_1}(\Om)$ such that $F_j\to\pt_{tt}\psi$ uniformly in $V$. For example, approximate the values of $\pt_{tt}\psi$ on a refining time mesh in the dense subspace and interpolate linearly. Set
	\[
	\psi_j(t)=\int_t^T(s-t)F_j(s)\,\df s .
	\]
Then $\psi_j\in C^2([0,T];H^1_{\Ga_1}(\Om))$, $\psi_j(T)=\pt_t\psi_j(T)=0$, and $\psi_j\to\psi$ in $C^2([0,T];V)$. Passing to the limit in \eqref{06.19.15} gives the identity for every admissible $\psi$. By \eqref{06.19.6}, \eqref{06.19.17} and Proposition \ref{06.10.P1}, $\vp_0=\vp$. Every sequence $\e\to0^+$ therefore has a subsequence with these same limits, which proves convergence of the entire family.
\end{proof}

\begin{remark}\label{12.11.R2}
The weak-* convergences established above do not, in general, imply weak convergence of the velocities at every fixed time. Nevertheless, by the weak lower semicontinuity of the weighted energy norms and the inequality $w\leq w_\e$, we have
	\begin{equation*}
		\int_0^T\eta(t)E_0(t)\df t
		\leq
		\liminf_{\e\ra0^+}
		\int_0^T\eta(t)E_\e(t)\df t,
	\end{equation*}
for every nonnegative $\eta\in C_0^\iy(0,T)$. Combined with the convergence of the initial energies and the continuity of $E_0$, this inequality allows us to transfer uniform energy decay estimates for the approximate systems to the original degenerate system. Section \ref{S4} uses this observation in a conditional exponential decay result.
\end{remark}

\section{Boundary stabilization and the interface term}\label{S4}

We first prove strong stability and two uniform decay statements without imposing any regularity on the interface. We then examine the contribution of the interface to the radial multiplier identity and give a sufficient condition for uniform exponential decay.

\subsection{Strong stability and uniform decay for regular data}\label{S4.stability}

For this subsection we include the endpoint $\e=R_0$ by using \eqref{12.20.1} also at $\e=R_0$. The proofs of Theorem~\ref{06.18.T1} and Proposition~\ref{06.19.P1} apply unchanged at this endpoint, since $B(0,8R_0)\subset\Om$. Let $S_\e(t)$ be the homogeneous solution semigroup on $\mcH_\e=V_\e\times H$, with generator $\mf{A}_\e$ given by \eqref{12.12.2}--\eqref{12.11.13}. We use the notation
\[
D_\e:=D(\mf{A}_\e),\qquad
\|U\|_{D_\e}^2:=\|U\|_{\mcH_\e}^2+
\|\mf{A}_\e U\|_{\mcH_\e}^2,\qquad
E_\e(t;U):=\tfrac12\|S_\e(t)U\|_{\mcH_\e}^2 .
\]
In particular, $V_0=V$ and $a_0=a$.

\begin{theorem}\label{12.11.T1}
For every $\e\in[0,R_0]$ and $U\in\mcH_\e$, $E_\e(t;U)\to0$ as $t\to\infty$. Moreover,
	\begin{align}
		&\lim_{t\to\infty}\sup_{0\le\e\le R_0}E_\e(t;U)=0
		\quad\text{for each fixed }U\in H^1_{\Ga_1}(\Om)\times H,
		\label{12.13.1}\\
		&\lim_{t\to\infty}\sup_{0\le\e\le R_0}
		\ \sup_{\substack{U\in D_\e\\ \|U\|_{D_\e}\le1}}
		E_\e(t;U)=0. \label{12.13.2}
	\end{align}
\end{theorem}

\begin{proof}
\emph{Step 1. Compactness of the initial states.}
Let $\e_j\to b\in[0,R_0]$ and $U_j=(u_j,v_j)\in D_{\e_j}$ with $\|U_j\|_{D_{\e_j}}\le1$. Set $h_j=\Div(w_{\e_j}\nabla u_j)$. By the definition of the graph norm,
	\[
	a_{\e_j}(u_j,u_j)+\|v_j\|_H^2+
	a_{\e_j}(v_j,v_j)+\|h_j\|_H^2\le1.
	\]
If $b=0$, the inequality $w_{\e_j}\ge w$ bounds $u_j$ and $v_j$ in $V_0$. If $b>0$, then $\e_j\ge b/2$ for all sufficiently large $j$, so $w_{\e_j}\ge(3b/16)^\al$ and both sequences are bounded in $V_b=H^1_{\Ga_1}(\Om)$. In either case, after passing to a subsequence, we have
	\[
	\begin{aligned}
		(u_j,v_j)&\rightharpoonup(u,v) &&\text{in } V_b\times V_b,
		& h_j&\rightharpoonup h &&\text{in } H,\\
		(u_j,v_j)&\to(u,v) &&\text{in }H\times H,
		&(\ga u_j,\ga v_j)&\to(\ga u,\ga v)
		&&\text{in }L^2(\pt\Om)^2 .
	\end{aligned}
	\]
	The strong convergences follow from Lemma~\ref{06.09.L1},
	Remark~\ref{06.10.R1} and the continuous embedding $V_b\hra V$.
	
	Write $W=H^1_{\Ga_1}(\Om)$. For $b>0$ we have
	$w_{\e_j}\to w_b$ uniformly on $\ol\Om$ by the defining formula
	for the coefficients. For $b=0$ we use $0\le w_{\e_j}-w\le
	\min\{w_{\e_j},\e_j^\al\}$ and the Cauchy--Schwarz inequality to obtain
	\begin{equation}\label{eq:s4-form}
		|a_{\e_j}(z,\psi)-a_0(z,\psi)|
		\le a_{\e_j}(z,z)^{1/2}\e_j^{\al/2}\|\nabla\psi\|_{L^2(\Om)}
		\qquad(z\in V_{\e_j},\ \psi\in W).
	\end{equation}
	For $\e_j=0$ the left-hand side is zero. Passing to the limit in
	\eqref{12.11.13} first for $\psi\in W$, then using the density of
	$W$ in $V_b$ from Remark~\ref{06.19.R4}, yields
	\[
	a_b(u,\psi)=-(h,\psi)_H-(\be\ga v,\ga\psi)_{L^2(\Ga_0)}
	\qquad(\psi\in V_b).
	\]
	Hence $U=(u,v)\in D_b$ and $h=\Div(w_b\nabla u)$. Testing the
	$j$th identity with $u_j$ and the limit identity with $u$ gives
	\[
	a_{\e_j}(u_j,u_j)=-(h_j,u_j)_H
	-(\be\ga v_j,\ga u_j)_{L^2(\Ga_0)}\longrightarrow a_b(u,u).
	\]
	Thus $E_{\e_j}(0;U_j)\to E_b(0;U)$. For $\e_j=b$ this also gives
	$U_j\to U$ in $\mcH_b$ by weak convergence and convergence of the
	norms. Consequently $D_b\hra\mcH_b$ is compact. Since
	$1\in\rho(\mf{A}_b)$, the resolvent $(I-\mf{A}_b)^{-1}$ maps
	$\mcH_b$ boundedly into $D_b$ and is compact on $\mcH_b$.
	
	\emph{Step 2. Exclusion of imaginary eigenvalues.}
	Work in the complexification of $\mcH_b$. Suppose that
	$U=(u,v)\in D_b$ satisfies $\mf{A}_b U=i\lambda U$ with $\lambda\in\R$.
	Then $v=i\lambda u$, and dissipativity gives
	\[
	0=\operatorname{Re}(\mf{A}_b U,U)_{\mcH_b}
	=-\|\sqrt{\be}\ga v\|_{L^2(\Ga_0)}^2.
	\]
	If $\lambda=0$, then $v=0$ and \eqref{12.11.13} with $\psi=u$
	gives $a_b(u,u)=0$. The Poincar\'e inequality yields $u=0$.
	
	Suppose that $\lambda\ne0$. Since $\be>0$ on $\Ga_0$, both
	$\ga u$ and the weak conormal derivative $w_b\pt_\nu u$ vanish
	there. In addition,
	\[
	\Div(w_b\nabla u)+\lambda^2u=0\qquad\text{in }\Om.
	\]
	Choose a ball $B$ centered at a point of the nonempty open
	boundary portion $\Ga_0$, small enough that $B\cap\pt\Om\subset\Ga_0$
	and $\ol B\cap\ol{B(0,R_0)}=\emptyset$. Extend $u$ by zero to
	$B\setminus\Om$. The extension $\widetilde u$ belongs to $H^1(B)$
	by the vanishing trace. Using restrictions of functions in
	$C_c^\infty(B)$ as tests in \eqref{12.11.13} and recalling that
	$w_b=|x|^\al$ on $B\cap\Om$, we obtain
	\[
	\Div(|x|^\al\nabla\widetilde u)+\lambda^2\widetilde u=0
	\qquad\text{in }\mathcal D'(B).
	\]
	The extension vanishes on a nonempty open subset of $B$ and hence
	to infinite order at any point of that subset.
	By unique continuation \cite[Proposition~2.1]{ArmSil}, applied
	to its real and imaginary parts, it vanishes throughout $B$.
	On every ball compactly contained in $\Om\setminus\{0\}$,
	$w_b$ is Lipschitz and bounded below by a positive constant.
	Since $N\ge2$, the punctured domain is connected. Repeated
	application of the same result along chains of overlapping balls
	gives $u=0$ a.e.\ in $\Om$, and hence $v=0$.
	
	Compactness of the resolvent now implies
	$\sigma(\mf{A}_b)\cap i\R=\emptyset$. The semigroup is contractive,
	so the stability theorem of Arendt and Batty \cite{AB} gives
	$E_b(t;U)\to0$ for every $U\in\mcH_b$.
	
	\emph{Step 3. Uniformity in the parameter.}
	Suppose that either \eqref{12.13.1} or \eqref{12.13.2} fails.
	There are $d>0$, times $t_j\to\infty$, parameters $\e_j\in[0,R_0]$
	and admissible data $U_j$ such that $E_{\e_j}(t_j;U_j)\ge d$.
	After extraction, $\e_j\to b\in[0,R_0]$. In the case of
	\eqref{12.13.2} apply Step~1. In the case of \eqref{12.13.1}
	take $U_j=U$ and use dominated convergence for the initial energies,
	since $w_{\e_j}\le M^\al$ and $w_{\e_j}\to w_b$ pointwise.
	In either case we have fixed $U=(u,v)\in\mcH_b$ such that
	\[
	U_j\to U\quad\text{in }H\times H,\qquad
	E_{\e_j}(0;U_j)\to E_b(0;U).
	\]
	
	By Step~2 choose $T>0$ such that $E_b(T;U)<d$.
	Write $(y_j,\pt_t y_j)=S_{\e_j}(t)U_j$ and
	$q_j=\pt_t(\sqrt{\be}\ga y_j)$. By \eqref{12.11.8},
	\[
	\sup_j\left(\sup_{0\le t\le T}
	\big[a_{\e_j}(y_j(t),y_j(t))+\|\pt_t y_j(t)\|_H^2\big]
	+\|q_j\|_{L^2(\Sigma_0)}^2\right)<\infty .
	\]
	As in Step~1, the displacements are bounded in $L^\infty(0,T;V_b)$
	after discarding finitely many terms. Along a further subsequence,
	\[
	\begin{aligned}
		y_j&\overset{*}{\rightharpoonup}y &&\text{in }L^\infty(0,T;V_b),\\
		\pt_t y_j&\overset{*}{\rightharpoonup}\pt_t y
		&&\text{in }L^\infty(0,T;H),\\
		q_j&\rightharpoonup q &&\text{in }L^2(\Sigma_0).
	\end{aligned}
	\]
	Distributional differentiation identifies the second limit
	as the time derivative of the first.
	The bounded trace map gives $\ga y_j\rightharpoonup\ga y$ in
	$L^2(\Sigma_0)$. Thus $q=\pt_t(\sqrt{\be}\ga y)$ in
	$\mathcal D'(\Sigma_0)$.
	
	Take $\psi\in C^2([0,T];W)$ with $\psi(T)=\pt_t\psi(T)=0$.
	In \eqref{06.19.12} the difference between the forms with
	parameters $\e_j$ and $b$ tends to zero after integration in time.
	For $b>0$ this follows from uniform convergence of the coefficients
	and the uniform $H^1$ bound. For $b=0$, \eqref{eq:s4-form} bounds
	the absolute value of the integrated difference by
	\[
	\e_j^{\al/2}\sup_{0\le t\le T}a_{\e_j}(y_j(t),y_j(t))^{1/2}
	\int_0^T\|\nabla\psi(t)\|_{L^2(\Om)}\,\df t\longrightarrow0 .
	\]
	Passing to the limit therefore gives
	\[
	\int_0^T\!\big[(y,\pt_{tt}\psi)_H+a_b(y,\psi)
	+(\sqrt{\be}q,\ga\psi)_{L^2(\Ga_0)}\big]\,\df t
	=(v,\psi(0))_H-(u,\pt_t\psi(0))_H .
	\]
	This identity extends to every $\psi\in C^2([0,T];V_b)$ with the
	same terminal conditions. Indeed, approximate $\pt_{tt}\psi$
	in $C([0,T];V_b)$ by piecewise linear functions
	$f_n\in C([0,T];W)$, using the density of $W$ in $V_b$. Then
	$\psi_n(t)=\int_t^T(s-t)f_n(s)\,\df s$ has both terminal values
	zero and converges to $\psi$ in $C^2([0,T];V_b)$.
	
	Proposition~\ref{06.19.P1} identifies $y$ as the displacement for
	$(b,U)$ and $q$ as its output $q_b$. Since $t_j\ge T$ eventually,
	monotonicity, \eqref{12.11.8} and weak lower semicontinuity give
	\[
	\begin{aligned}
		d&\le\limsup_{j\to\infty}E_{\e_j}(T;U_j)\\
		&=E_b(0;U)-\liminf_{j\to\infty}\|q_j\|_{L^2(\Sigma_0)}^2\\
		&\le E_b(0;U)-\|q_b\|_{L^2(\Sigma_0)}^2=E_b(T;U)<d .
	\end{aligned}
	\]
	This contradiction proves both assertions.
\end{proof}

\begin{remark}
	The data in \eqref{12.13.1} are fixed as $\e$ varies.
	In \eqref{12.13.2} they may vary with $\e$ under a uniform graph
	norm bound. Neither statement gives uniform decay on the energy
	unit balls of $\mcH_\e$.
\end{remark}

\subsection{A geometric restriction on the radial multiplier}\label{S4.1}

For the rest of this section let
$\Ga=\ol{\Ga_0}\cap\ol{\Ga_1}$, with closures taken in $\pt\Om$.
Assume that $\Ga$, if nonempty, is a compact $C^3$ submanifold
of dimension $N-2$, that $\pt\Om$ is $C^3$ near $\Ga$, and that
the two boundary portions lie locally on opposite sides of $\Ga$.
Let $\tau$ be the outward unit conormal of $\Ga_0$ in $\pt\Om$,
pointing into $\Ga_1$. By continuity, $\be=0$ on $\Ga$.

\begin{proposition}\label{prop:radial}
	Under \eqref{06.10.3} and the above interface assumptions, there
	exists $p\in\Ga$ such that $p\cdot\tau(p)>0$.
\end{proposition}

\begin{proof}
	Suppose that $x\cdot\tau(x)\le0$ throughout $\Ga$.
	Set $D=\Ga_1$ and $X(x)=x-\be(x)\nu(x)$ on $\pt\Om$.
	The flow of the tangential field $-X$ leaves $D$ positively
	invariant. To see this, note that the outward conormal of $D$
	is $-\tau$, so $(-X)\cdot(-\tau)=x\cdot\tau\le0$ on $\Ga$.
	Choose a boundary chart $(y,s)$ near an interface point in which
	$D=\{s\le0\}$. Along this flow, $\dot s=b(y,s)$ with $b(y,0)\le0$.
	Local Lipschitz continuity gives $b(y,s)\le Cs$ for $s>0$ in a
	smaller chart. Hence $s_+=\max\{s,0\}$ satisfies
	$\dot s_+\le Cs_+$ a.e. Gronwall's inequality prevents exit
	from $D$. If $\Ga$ is empty, $D$ is a union of boundary components
	and the same invariance holds.
	
	For $p\in D$ let $z'=-X(z)$ with $z(0)=p$. Then $\be(z(s))\le0$,
	and integration of $z'+z=\be(z)\nu(z)$ gives
	\[
	e^{-t}p-z(t)=\int_0^t e^{s-t}[-\be(z(s))]\nu(z(s))\,\df s .
	\]
	Let $\rho$ be the signed distance to $\pt\Om$, positive outside
	$\Om$. For all sufficiently small $t>0$ the segment from $z(t)$
	to $e^{-t}p$ lies in a tubular neighborhood of $p$.
	Since $\nabla\rho(p)=\nu(p)$, we have
	$\nabla\rho(q)\cdot\nu(z(s))\ge1/2$ for every $q$ on this segment
	and every $0\le s\le t$, after decreasing $t$ if necessary.
	Integrating along the segment and using $\rho(z(t))=0$, we obtain
	\[
	\rho(e^{-t}p)\ge \tfrac12\int_0^t e^{s-t}[-\be(z(s))]\,\df s\ge0 .
	\]
	Thus $p$ cannot be the first boundary point on a ray from the origin,
	as that would require $e^{-t}p\in\Om$ for small $t>0$.
	
	For $\theta\in\mathbb S^{N-1}$ let
	$r(\theta)=\min\{s>0:s\theta\in\pt\Om\}$. This minimum exists since
	$0\in\Om$ and $\Om$ is bounded. At $p=r(\theta)\theta$ we have
	$\be(p)>0$, and hence
	\[
	\left.\frac{\df}{\df s}\rho(s\theta)\right|_{s=r(\theta)}
	=\frac{\be(p)}{r(\theta)}>0 .
	\]
	The implicit function theorem gives a continuous local branch of
	boundary intersections. This branch still gives the first intersection
	for nearby directions, since the closed segment from $0$ to
	$(r(\theta)-\delta)\theta$ has positive distance from $\pt\Om$
	for every sufficiently small $\delta>0$. It follows that $r$ is continuous.
	
	The set $U=\{0\}\cup\{s\theta:\theta\in\mathbb S^{N-1},\
	0<s<r(\theta)\}$ is open in $\Om$. Its boundary is the radial graph
	$\{r(\theta)\theta:\theta\in\mathbb S^{N-1}\}\subset\pt\Om$,
	so $U$ is also relatively closed in $\Om$. Connectedness gives
	$U=\Om$, whence $\be>0$ everywhere on $\pt\Om$. This contradicts
	the nonempty relative interior of $\Ga_1$ in \eqref{06.10.3}.
\end{proof}

\subsection{The weighted Rellich identity}\label{S4.2}

\begin{lemma}\label{12.12.L1}
	Let $0<\e<R_0$ and $(u,v)\in D_\e$ be real-valued. Set
	$a=w_\e$, $h=\sqrt a$, $X_0u=x\cdot\nabla u$ and
	$F(u)=2(X_0u)\nabla u-x|\nabla u|^2$. Then
	\begin{equation}\label{12.12.1}
		\begin{aligned}
			2\int_\Om\Div(a\nabla u)X_0u\,\df x
			&=\int_\Om\big[(N-2)a+X_0a\big]|\nabla u|^2\,\df x\\
			&\quad+\int_{\pt\Om}aF(u)\cdot\nu\,\df S+R(hu).
		\end{aligned}
	\end{equation}
	The combined flux $aF(u)\cdot\nu$ belongs to $L^1(\pt\Om)$.
	With the normalization of \cite[Theorems~5 and~6]{Cornilleau},
	the interface term for $y=hu$ is
	\[
	R(y)=
	\begin{cases}
		\displaystyle\frac{\pi}{4}\sum_{p\in\Ga}
		c_p(y)^2\,p\cdot\tau(p),&N=2,\\[2mm]
		\displaystyle\int_\Ga (x\cdot\tau)|\zeta_y|^2\,\df\sigma,&N\ge3,
	\end{cases}
	\]
	where $c_p(y)$ and $\zeta_y$ denote the corresponding singular
	coefficients.
\end{lemma}

\begin{proof}
	For fixed $\e>0$, the functions $a,h\in C^{2,1}(\ol\Om)$ are
	strictly positive. The distributional product rule gives
	\[
	\De u=a^{-1}\big(\Div(a\nabla u)-\nabla a\cdot\nabla u\big)\in H,
	\qquad
	\De y=h\De u+2\nabla h\cdot\nabla u+u\De h\in H .
	\]
	Taking $\phi/a$ as a test in \eqref{12.11.13} gives
	\begin{equation}\label{eq:s4-green}
		\int_\Om\big(\phi\De u+\nabla\phi\cdot\nabla u\big)\,\df x
		=-\int_{\Ga_0}a^{-1}\be(\ga v)(\ga\phi)\,\df S
		\qquad(\phi\in V_\e).
	\end{equation}
	Thus $\ga y=0$ on $\Ga_1$ and, on $\Ga_0$,
	\[
	\pt_\nu y=-h^{-1}\be\ga v+(\pt_\nu h)\ga u
	\in H^{1/2}(\Ga_0).
	\]
	Here $u,v\in H^1(\Om)$ and the boundary coefficients are Lipschitz.
	Local $H^2$ regularity for each pure boundary condition justifies
	the gradient traces away from $\Ga$.
	
	Apply \cite[Theorems~5 and~6]{Cornilleau} to $y$ with $m(x)=x$.
	Their condition (2) reduces to $N>N-2$. The assumed smoothness,
	$m\cdot\nu=0$ on $\Ga$ and the positive surface measure of
	$\Ga_1$ give their condition (3). In dimension two each opening angle
	at the interface is $\pi$. We use the identities before imposing
	the extra sign assumption of \cite[Corollary~7]{Cornilleau}.
	They give
	$F(y)\cdot\nu\in L^1(\pt\Om)$ and
	\[
	\int_\Om \big[2\De y\,X_0y-(N-2)|\nabla y|^2\big]\,\df x
	=\int_{\pt\Om}F(y)\cdot\nu\,\df S+R(y).
	\]
	
	Put $B=X_0a$. Since $\nabla h$ is radial, expansion of the flux gives
	\[
	F(y)=aF(u)+G,\qquad
	G=(Bu)\nabla u+u^2|\nabla h|^2x .
	\]
	We justify the divergence formula for $G$ without assuming that
	$u\in H^2(\Om)$. Since $B\in W^{1,\infty}(\Om)$, $Bu\in V_\e$ and
	\[
	\Div\big((Bu)\nabla u\big)=(Bu)\De u+\nabla(Bu)\cdot\nabla u
	\in L^1(\Om)
	\]
	in distributions. This follows by testing $\De u$ against
	$(Bu)\eta$ for $\eta\in C_c^\infty(\Om)$. Formula
	\eqref{eq:s4-green} with $\phi=Bu$ gives the integral of this
	divergence. It equals the integral of the local boundary flux, which is
	$-Ba^{-1}\be(\ga u)(\ga v)$ on $\Ga_0$ and zero on the interior
	of $\Ga_1$. The second term of $G$ belongs to $W^{1,1}(\Om;\R^N)$.
	Consequently $G\cdot\nu\in L^1(\pt\Om)$ and
	\[
	\int_\Om\Div G\,\df x=\int_{\pt\Om}G\cdot\nu\,\df S .
	\]
	In particular $aF(u)\cdot\nu$ is integrable. By interior $H^2$
	regularity, the following identity holds a.e.\ in $\Om$,
	\[
	\begin{aligned}
		2\De y\,X_0y-(N-2)|\nabla y|^2
		&=2\Div(a\nabla u)X_0u\\
		&\quad-\big[(N-2)a+B\big]|\nabla u|^2+\Div G .
	\end{aligned}
	\]
	Integration and cancellation of the two contributions of $G$
	prove \eqref{12.12.1}.
\end{proof}

\begin{example}\label{ex:hole}
	Take $N=2$, $\Om=B(0,4)\setminus\ol{B((2,0),1)}$ and fix
	$0<\e<R_0$. Write $a=w_\e$ and use $F$ from Lemma~\ref{12.12.L1}.
	On the inner circle $\nu=(2,0)-x$ and $\be=3-2x_1$, since
	$|x|^2=4x_1-3$ there. At $p=(3/2,\sqrt{3}/2)$ we have $\be(p)=0$.
	The derivative of $\nu$ in each tangential direction is the negative
	of that direction. Hence $\nabla_{\pt\Om}\be(p)=-p$ and
	$p\cdot\tau(p)=|p|=\sqrt{3}>0$.
	
	Choose boundary normal coordinates $(s,r)$ centered at $p$, where
	$s$ is signed arclength increasing into $\Ga_0$ and $r$ is inward
	distance. Write $(s,r)=\ell(\cos\theta,\sin\theta)$,
	$0<\theta<\pi$. With a smooth radial cutoff $\chi$ supported in
	the chart and equal to one near zero, set
	\[
	u=\chi(\ell)\ell^{1/2}\cos(\theta/2),\qquad v=0,
	\]
	extending $u$ by zero outside the chart. Then $u\in H^1(\Om)$,
	$u=0$ on $\Ga_1$ and $\pt_\nu u=0$ on $\Ga_0$ away from $p$.
	The leading profile is harmonic in the flat coordinates. The
	second-order coefficients of the Laplacian differ from the identity
	by $O(\ell)$ and the first-order coefficients are bounded. Thus
	$\Div(a\nabla u)=O(\ell^{-1/2})$ near $p$ and belongs to $L^2(\Om)$.
	Excision of $\{\ell<d\}$ gives Green's formula for bounded tests in
	$V_\e$, since the inner flux against each such test is $O(\sqrt d)$.
	Approximating arbitrary tests by their truncations gives
	\eqref{12.11.13}, so $(u,0)\in D_\e$.
	
	In the orthonormal frame $(-\tau(p),-\nu(p))$ the gradient on
	$\ell=d$ and the outward normal of the truncated domain satisfy
	\[
	\nabla u=\frac{(\cos(\theta/2),\sin(\theta/2))}{2\sqrt d}
	+O(\sqrt d),\qquad
	\nu_d=-(\cos\theta,\sin\theta)+O(d).
	\]
	Since $p$ has coordinates $(-p\cdot\tau(p),0)$ in this frame,
	\[
	aF(u)\cdot\nu_d=
	\frac{a(p)\,p\cdot\tau(p)}{4d}
	\big[2\cos^2(\theta/2)-\cos\theta\big]+O(1).
	\]
	The bracket equals one and the arc element is $d(1+O(d))\,\df\theta$.
	The flux on the original boundary is integrable near $p$, since
	$\be=O(\ell)$ and $|\nabla u|^2=O(\ell^{-1})$ on the two sides.
	The identity on the truncated domain therefore yields
	\[
	R(hu)=\lim_{d\downarrow0}\int_{\ell=d}aF(u)\cdot\nu_d\,\df S
	=\frac{\pi}{4}a(p)\,p\cdot\tau(p)>0 .
	\]
	Omitting $R(hu)$ from the right-hand side of \eqref{12.12.1}
	would thus give a false upper bound for the left-hand side.
\end{example}

\begin{remark}
	Even for fixed $\e>0$ the interface term in Example~\ref{ex:hole}
	has no pointwise bound by a constant times the energy. Indeed,
	replace the cutoff by $\chi(\ell/\delta)$ with $0<\delta<1$.
	The singular coefficient is unchanged. The squared gradient is
	$O(\ell^{-1})$ on the support, which has radius $O(\delta)$.
	Hence the initial energy is $O(\delta)$ while the interface term
	is the same positive constant and the initial dissipation is zero.
	This construction leaves open the possibility of a time-integrated
	estimate.
\end{remark}

\subsection{A sufficient estimate for exponential decay}\label{S4.3}

Set $\mu=N-1+\al/2$ and $k=(2-\al)/2>0$.
By Remarks~\ref{06.10.R1} and~\ref{06.19.R3}, there exists
$C_1>0$, independent of $\e$, such that
\[
\int_{\Ga_0}\be|\ga u|^2\,\df S\le C_1a_\e(u,u)
\qquad(u\in V_\e).
\]
For $0<\e<R_0$ let $(u,v)=(\vp_\e,\pt_t\vp_\e)$ be a real
homogeneous strong solution with energy $E_\e$. Write
\[
\begin{aligned}
	I_\e(t)&=(v,2x\cdot\nabla u+\mu u)_H,
	&D(t)&=\int_{\Ga_0}\be|\ga v|^2\,\df S,\\
	R_\e(t)&=R(\sqrt{w_\e}\,u(t)),
	&R_\e^+(t)&=\max\{R_\e(t),0\}.
\end{aligned}
\]
Here the positive part is taken after evaluating the entire
interface term in Lemma~\ref{12.12.L1}.

\begin{proposition}\label{prop:transfer}
	Suppose there exist $0\le\theta<k$ and $B_0\ge0$, independent of
	$\e\in(0,R_0)$, the solution and $T$, such that every such strong
	solution satisfies $R_\e^+\in L^1_{\rm loc}([0,\infty))$ and
	\begin{equation}\label{eq:missing}
		\int_0^T R_\e^+(t)\,\df t
		\le\theta\int_0^T E_\e(t)\,\df t+B_0 E_\e(0)
		\qquad(T>0).
	\end{equation}
	Then there exist $C,\om>0$ independent of $\e\in[0,R_0)$ such that
	\[
	E_\e(t;U)\le C e^{-\om t} E_\e(0;U)
	\qquad(U\in\mcH_\e,\ t\ge0).
	\]
\end{proposition}

\begin{proof}
	For $\e>0$, the bound $|x|^2\le M^{2-\al}w_\e$ and the uniform
	Poincar\'e inequality yield
	\[
	|I_\e(t)|\le C_0E_\e(t),\qquad
	C_0=2M^{(2-\al)/2}+\mu\sqrt{C_P}.
	\]
	Since $u\in C^1([0,T];V_\e)$ and $v\in C^1([0,T];H)$, we can
	differentiate $I_\e$. The Gauss--Green formula for $v^2\in
	W^{1,1}(\Om)$ and $\ga v=0$ on $\Ga_1$ give
	\[
	2(v,x\cdot\nabla v)_H=D(t)-N\|v\|_H^2 .
	\]
	Using \eqref{12.11.13} and \eqref{12.12.1}, we find
	\[
	\begin{aligned}
		I_\e'={}&(\mu-N)\|v\|_H^2+
		\int_\Om\big[(N-2-\mu)w_\e+X_0w_\e\big]|\nabla u|^2\,\df x\\
		&+D(t)-\mu\int_{\Ga_0}\be(\ga u)(\ga v)\,\df S
		+\int_{\pt\Om}w_\e F(u)\cdot\nu\,\df S+R_\e(t).
	\end{aligned}
	\]
	Since $\mu-N=N-2+\al-\mu=-k$ and $X_0w_\e\le\al w_\e$,
	the first line is bounded above by $-2kE_\e$.
	
	Away from $\Ga$, the flux on the Dirichlet side equals
	$\be w_\e|\pt_\nu u|^2\le0$. On $\Ga_0$ the boundary condition gives
	\[
	\begin{aligned}
		w_\e F(u)\cdot\nu
		&=-\be w_\e|\nabla u+w_\e^{-1}x\ga v|^2
		+\be |x|^2w_\e^{-1}|\ga v|^2\\
		&\le M^{2-\al}\be|\ga v|^2 .
	\end{aligned}
	\]
	These bounds apply to the integrable combined flux in
	Lemma~\ref{12.12.L1}. By the Cauchy--Schwarz and Young inequalities,
	\[
	\mu\left|\int_{\Ga_0}\be(\ga u)(\ga v)\,\df S\right|
	\le\mu\sqrt{2C_1E_\e D(t)}
	\le kE_\e+\frac{\mu^2C_1}{2k}D(t).
	\]
	Consequently,
	\[
	I_\e'\le-kE_\e+C_2D(t)+R_\e^+(t),\qquad
	C_2=1+M^{2-\al}+\frac{\mu^2 C_1}{2k}.
	\]
	Integrating, using $E_\e'=-D$ and applying \eqref{eq:missing}, we get
	\[
	\begin{aligned}
		(k-\theta)\int_0^T E_\e(t)\,\df t
		&\le I_\e(0)-I_\e(T)+C_2(E_\e(0)-E_\e(T))+B_0E_\e(0)\\
		&\le(2C_0+C_2+B_0)E_\e(0).
	\end{aligned}
	\]
	Set $K=(2C_0+C_2+B_0)/(k-\theta)$. Monotonicity gives
	\[
	2K E_\e(2K)\le\int_0^{2K}E_\e(t)\,\df t\le K E_\e(0).
	\]
	Since $S_\e(t)D_\e\subset D_\e$, we can repeat this estimate on
	successive intervals of length $2K$. Thus
	\[
	E_\e(t)\le 2^{-\lfloor t/(2K)\rfloor}E_\e(0)
	\le 2e^{-\om t}E_\e(0),\qquad \om=\frac{\log 2}{2K}.
	\]
	Density of $D_\e$ in $\mcH_\e$ extends the estimate to all energy
	data for each $0<\e<R_0$.
	
	Finally, take fixed data $U\in H^1_{\Ga_1}(\Om)\times H$.
	Dominated convergence gives $E_\e(0;U)\to E_0(0;U)$ as $\e\to0^+$.
	Remark~\ref{12.11.R2} implies, for every $T>0$ and nonnegative
	$\chi\in C_c^\infty(0,T)$,
	\[
	\int_0^T\chi(t)E_0(t;U)\,\df t
	\le 2E_0(0;U)\int_0^T\chi(t)e^{-\om t}\,\df t .
	\]
	Continuity of $E_0$ yields the desired pointwise estimate. Density
	of the common data in $V\times H$ then gives the assertion for
	$\e=0$.
\end{proof}

\begin{remark}
	The conclusion of Proposition~\ref{prop:transfer} also holds
	for $0\le\theta<2k=2-\al$. Indeed, choose $0<\eta<2k-\theta$
	and use
	\[
	\mu\sqrt{2C_1E_\e D(t)}\le\eta E_\e+
	\frac{\mu^2 C_1}{2\eta}D(t).
	\]
	The coefficient of $\int_0^T E_\e(t)\,\df t$ after absorption is
	$2k-\eta-\theta>0$. The proof then applies with
	\[
	K=\frac{2C_0+1+M^{2-\al}+\mu^2 C_1/(2\eta)+B_0}
	{2k-\eta-\theta}.
	\]
\end{remark}

\begin{remark}
	Estimate \eqref{eq:missing} is an additional hypothesis in
	Proposition~\ref{prop:transfer}. Proposition~\ref{prop:radial}
	rules out $x\cdot\tau\le0$ everywhere on the interface for the
	partition \eqref{06.10.3}. Example~\ref{ex:hole} shows why the
	positive contribution cannot simply be omitted. Whether the
	original assumptions alone imply uniform exponential decay
	remains unresolved by this argument.
\end{remark}

\section*{Conflict of interest}
The authors declare that they have no conflict of interest.

\section*{Data availability}
No external datasets were used in this article. All results are established
analytically.

\end{document}